\documentclass[11pt]{amsart}
\usepackage{amssymb,amsthm,amsmath}
\usepackage[margin=1.1in]{geometry}
\usepackage{cite}
\usepackage{tikz}
\usetikzlibrary{calc}
\usepackage{booktabs}
\usepackage[hidelinks]{hyperref}

\title[Slices and sections of simplices]{Slices and sections of simplices: \\ formulas, history, and the state of the art}

\author{Jean-Luc Marichal}
\address{University of Luxembourg, Department of Mathematics, Maison du Nombre, 6, avenue de la Fonte, L-4364 Esch-sur-Alzette, Luxembourg}
\email{jean-luc.marichal[at]uni.lu}

\date{17 December 2026}

\theoremstyle{plain}
\newtheorem{theorem}{Theorem}[section]
\newtheorem{lemma}[theorem]{Lemma}
\newtheorem{proposition}[theorem]{Proposition}
\newtheorem{corollary}[theorem]{Corollary}

\theoremstyle{definition}

\newtheorem{example}[theorem]{Example}

\theoremstyle{remark}
\newtheorem{remark}[theorem]{Remark}

\numberwithin{equation}{section}

\DeclareMathOperator*{\argmin}{arg\,min}
\newcommand{\R}{\mathbb{R}}

\newcommand{\Cdot}{\boldsymbol{\cdot}}
\newcommand{\abs}[1]{\left\lvert#1\right\rvert}
\newcommand{\Vol}{\mathrm{Vol}}
\newcommand{\bfx}{\mathbf{x}}
\newcommand{\bfv}{\mathbf{v}}
\newcommand{\bfw}{\mathbf{w}}

\newcommand{\dd}[2]{\Delta\big[#1:#2\big]}

\begin{document}

\begin{abstract}
This expository paper is devoted to the volumes of the convex bodies obtained by intersecting an arbitrary $n$-simplex with a halfspace (\emph{slices}), with a slab, or with a hyperplane (\emph{sections}). These volumes admit simple closed-form expressions in terms of the values taken at the vertices by the linear form defining the hyperplane; equivalently, they are divided differences of truncated powers, that is, integrals and values of B-splines. These formulas have been discovered several times, often independently, in approximation theory, probability, geometry, and optimization. We present them in a unified way, with two different proofs, one of which is an elementary signed simplicial decomposition in the spirit of the treatment of the unit cube by Marichal and Mossinghoff. We then survey their history and their applications, including a simple formula for the volume of the medial sections of an arbitrary simplex, which gives a short proof of Yetter's theorem on their squared volumes, the maximal section of a tetrahedron in a prescribed direction, the distribution of linear combinations of uniform order statistics, and the B-splines of Curry and Schoenberg. We conclude with a short overview of extremal sections of simplices and some open problems.
\end{abstract}



\maketitle

\section{Introduction}

We consider the volumes of portions of $n$-simplices (i.e., $n$-dimensional simplices) determined by hyperplanes: \emph{slices}, created by intersecting an $n$-simplex with a halfspace, \emph{slabs}, formed as the portion of an $n$-simplex lying between two parallel hyperplanes, and \emph{sections}, obtained by intersecting an $n$-simplex with a hyperplane. These objects occur naturally in several fields, including convex geometry, probability, approximation theory, numerical analysis, and optimization.

The basic volume formulas are classical, but their history is remarkably scattered. The formula for sections is implicit in the 1966 construction of B-splines by Curry and Schoenberg~\cite{CurSch66}, and the formula for slices was obtained, often independently and with no reference to one another, in probability and statistics~\cite{DemKle68,Kab70,Ali73,Wei71}, in geometry~\cite{Var73,Ger81,ChoCho01}, and in optimization~\cite{Las15}. Meanwhile, the extremal problems for sections of simplices, which go back to the 1960s and early 1970s~\cite{Egg63,Wal68,Phi72}, have become a very active area of research~\cite{NayTko23}.

The aim of this paper is expository. We gather these formulas, give two short proofs of them that illustrate different points of view (and mention two others, based on the Laplace transform and on Lawrence's formula), and survey their history, their applications, and the current state of knowledge on extremal sections. One of the proofs is an elementary signed decomposition of a slice into $n+1$ simplices, which parallels the combinatorial method used by Marichal and Mossinghoff~\cite{MarMos08} for slices, slabs, and sections of the unit hypercube. The same decomposition was sketched by Dempster and Kleyle~\cite{DemKle68} for the standard simplex, the identification of the simplices and of their volumes being left to the reader; we give it in full for an arbitrary simplex, with the explicit simplices and their volumes (Lemmas~\ref{claim:trS}--\ref{claim:AltSum}). The form \eqref{eq:medial1} of the volume of medial sections and its derivation from the divided difference formula (Proposition~\ref{prop:MedSect}) and Theorem~\ref{thm:max3} on maximal sections of a tetrahedron are new, and so are a vector form of \eqref{eq:medial1} (Corollary~\ref{cor:vecmed}), which yields a short proof of Yetter's theorem on medial sections in all dimensions, and the sharp upper bound for the ratio of a medial section to the largest facet (Corollary~\ref{cor:medfacet}); we also give a short proof of the uniqueness of the maximal section in a prescribed direction (Proposition~\ref{prop:maxgeneral}). Finally, we point out (Section~\ref{sec:Lawrence}) that the formulas for the simplex and for the cube are two instances of Lawrence's formula for the volume of a simple polytope.

\subsection*{Organization}
In Section~\ref{sec:prelim} we recall two classical formulas for the volume of a simplex and the basic facts on divided differences. Section~\ref{sec:slices} is devoted to the volume of slices and slabs: we state the formula (Theorem~\ref{thm:mainmain}), give a combinatorial proof and a proof based on the Hermite--Genocchi formula, and describe the other approaches found in the literature. Section~\ref{sec:sections} deals with sections, including medial sections and maximal sections in a prescribed direction. Section~\ref{sec:extremal} briefly surveys extremal sections of simplices and lists two open problems. Section~\ref{sec:applications} presents applications in probability and approximation theory. The more technical proofs are gathered in the Appendix.

\subsection*{Notation}
Throughout, $n\geqslant 1$ is an integer, and $S$ denotes an arbitrary $n$-simplex in $\R^n$, with vertices $\bfv_i=(v_{i1},\ldots,v_{in})$ $(i=0,\ldots,n)$. We denote by $S'$ the \emph{standard} $n$-simplex
$$
S' ~=~ \Big\{\bfx\in [0,1]^n : \sum_{i=1}^n x_i\leqslant 1\Big\}\, ,
$$
whose vertices are $\mathbf{0}$ and the standard unit vectors $\mathbf{e}_1,\ldots,\mathbf{e}_n$, and whose volume is $\Vol_n(S')=1/n!$.

For a nonzero vector $\bfw=(w_1,\ldots,w_n)\in\R^n$ and a real number $z$, we consider the halfspace $G_{\bfw,z}$ and the hyperplane $H_{\bfw,z}$ defined by
$$
G_{\bfw,z} ~=~ \big\{\bfx\in\R^n : \bfw\Cdot\bfx\leqslant z\big\}\quad\text{and}\quad H_{\bfw,z} ~=~ \big\{\bfx\in\R^n : \bfw\Cdot\bfx = z\big\}\, .
$$
Thus $G_{\bfw,z}\cap S$ is a slice and $H_{\bfw,z}\cap S$ is a section of $S$. (The terminology varies: Lasserre~\cite{Las15} swaps ``slice'' and ``section'', and the literature on extremal problems often uses both words for hyperplane sections.) The numbers
$$
c_k ~=~ \bfw\Cdot\bfv_k\qquad (k=0,\ldots,n),
$$
i.e., the values of the linear form $\bfx\mapsto\bfw\Cdot\bfx$ at the vertices of $S$, play a central role (they depend on $\bfw$, which will always be clear from the context); we set $c_{\min}=\min_kc_k$ and $c_{\max}=\max_kc_k$. We let $\|\bfw\|_2=(\sum_{i=1}^n w_i^2)^{1/2}$ denote the Euclidean norm of $\bfw$.

For a real number $x$ and an integer $k\geqslant 0$, we set
$$
x_+^k=\begin{cases}x^k, & \text{if } x>0,\\ 0, & \text{if } x\leqslant 0,\end{cases}\qquad\quad
x_-^k=\begin{cases}x^k, & \text{if } x<0,\\ 0, & \text{if } x\geqslant 0.\end{cases}
$$
Thus $x^k=x_+^k+x_-^k$ whenever $x\neq 0$ or $k\geqslant 1$. We write $x_\pm=x_\pm^1$; note that, with this convention, $x_-\leqslant 0$ and $(t-z)_-^k=(-1)^k(z-t)_+^k$.

\section{Preliminaries}\label{sec:prelim}

\subsection{Volume of a simplex}
The volume of $S$ is given by the classical formula
\begin{equation}\label{eq:volS}
\Vol_n(S) ~=~ \frac{1}{n!}\,\abs{\det V}\, ,
\end{equation}
where $V$ is the $(n+1)\times (n+1)$ matrix whose $k$th column ($k=0,\ldots,n$) is $(\bfv_k~1)^T$; see, e.g., \cite[p.~124]{Som29}. When $S$ is described by inequalities rather than by its vertices, its volume can be read off the coefficients. Suppose that $S$ is the set of solutions of the $n+1$ inequalities
\begin{equation}\label{eq:defhyp}
a_{i0}+\sum_{j=1}^n a_{ij}\, x_j ~\leqslant ~0\qquad (i=0,\ldots,n),
\end{equation}
let $A^{\circ}$ be the $(n+1)\times (n+1)$ matrix whose $ij$-entry is $a_{ij}$ ($i,j=0,\ldots,n$), and denote by $A^{\circ}_{ij}$ the cofactor of $a_{ij}$ in $A^{\circ}$. The following result seems to have been first established (from \eqref{eq:volS}) by Slepian~\cite[p.~799]{Sle69} (see also \cite{Ali70}); it was rediscovered by Roos~\cite{Roo87} by induction on $n$, and independently by Klebaner et al.~\cite{KleSudWat89} using linear algebra and multiple integration; the latter authors also give the volumes of all the lower-dimensional faces of $S$ in terms of the coefficients $a_{ij}$, and note that for $n=3$ such formulas go back to Joachimsthal (1850).

\begin{proposition}\label{prop:CharNSimplex}
The set defined by \eqref{eq:defhyp} is an $n$-simplex (i.e., bounded and full-dimensional) if and only if $\det(A^{\circ})\, A^{\circ}_{i0}<0$ for all $i=0,\ldots,n$. In this case, the vertex $\bfv_i$ that does not satisfy the $i$th inequality with equality has the coordinates $v_{ij}=A_{ij}^{\circ}/A_{i0}^{\circ}$ $(j=1,\ldots,n)$, and
$$
\Vol_n(S) ~=~ \frac{\abs{\det A^{\circ}}^n}{n!\,\prod_{i=0}^n \abs{A^{\circ}_{i0}}}\, .
$$
\end{proposition}

\subsection{Divided differences}
Let $f\colon\R\to\R$ be a sufficiently differentiable function. Recall that the \emph{$n$th order divided difference} of $f$ is the symmetric function $(a_0,\ldots,a_n)\mapsto \dd{f}{a_0,\ldots,a_n}$, where $\dd{f}{a_0,\ldots,a_n}$ is the coefficient of $x^n$ in the polynomial of degree at most $n$ that interpolates $f$ at the points $a_0,\ldots,a_n$ (in the sense of Hermite interpolation when some points coincide). For general background on divided differences, see, e.g., \cite{Dav75,DeVLor93,Pow81} and the survey of de Boor~\cite{deB05}. If the points $a_0,\ldots,a_n$ are pairwise distinct, then
\begin{equation}\label{eq:dvddp}
\dd{f}{a_0,\ldots,a_n}~=~\sum_{k=0}^n\frac{f(a_k)}{\prod_{i\neq k}(a_k-a_i)}\, .
\end{equation}
Otherwise, the divided difference is a fixed linear combination of values and derivatives of $f$ at the nodes, obtained by a limit process. In particular, if $f$ vanishes in a neighborhood of every node except a simple node $b$, then $\dd{f}{a_0,\ldots,a_n}=f(b)/\prod_{a_i\neq b}(b-a_i)$, the product being taken with multiplicities. For instance, if $a_{k+1},\ldots,a_n$ differ from $a_0$,
\begin{equation}\label{eq:ddlimproc2}
\dd{f}{\underbrace{a_0,\ldots,a_0}_{k+1},a_{k+1},\ldots,a_n} ~=~ \frac{1}{k!}\,\frac{\partial^k}{\partial t^k}\,\dd{f}{t,a_{k+1},\ldots,a_n}\Big|_{t=a_0}\, .
\end{equation}
Divided differences of order $n$ annihilate polynomials of degree less than $n$, and they commute with translations:
\begin{equation}\label{eq:DDtranslation}
\dd{f({\,\Cdot\,}-z)}{a_0,\ldots,a_n} ~=~ \dd{f}{a_0-z,\ldots,a_n-z}\qquad (z\in\R).
\end{equation}

The following integral representation, known as the Hermite--Genocchi formula, expresses the $n$th divided difference as an integral over $S'$; see, e.g., \cite[Chapter~4]{DeVLor93}.

\begin{proposition}[Hermite--Genocchi]\label{prop:HG}
Let $f\colon\R\to\R$ be an $(n-1)$ times differentiable function such that $f^{(n-1)}$ is absolutely continuous, and let $a_0,\ldots,a_n$ be real numbers, not necessarily distinct but not all equal. Then
\begin{equation}\label{eq:HGf1}
\dd{f}{a_0,\ldots,a_n} ~=~ \int_{S'}f^{(n)}\Big(\sum_{i=0}^n a_i{\,}x_i\Big)\, dx_1\cdots{\,}dx_n\, ,
\end{equation}
where $x_0=1-\sum_{i=1}^nx_i$.
\end{proposition}

\section{Slices and slabs}\label{sec:slices}

\subsection{The formula}
The volume of a slice of an arbitrary simplex is given by the following result, which we state in general and in expanded form.

\begin{theorem}\label{thm:mainmain}
Let $\bfv_0,\ldots,\bfv_n$ be the vertices of an $n$-simplex $S$, let $\bfw\in\R^n\setminus\{\mathbf{0}\}$, and let $z\in\R$. Then
\begin{equation}\label{eq:mainDD2}
\frac{\Vol_n(G_{\bfw,z}\cap S)}{\Vol_n(S)} ~=~ \dd{({\,\Cdot\,}-z)_{-}^n}{c_0,\ldots,c_n}\, .
\end{equation}
If the numbers $c_0,\ldots,c_n$ are pairwise distinct, then
\begin{equation}\label{eq:mainmain2}
\frac{\Vol_n(G_{\bfw,z}\cap S)}{\Vol_n(S)} ~=~ \sum_{k=0}^n\frac{(c_k-z)_{-}^n}{\prod_{i\neq k}(c_k-c_i)} ~=~ \sum_{k\,:\,c_k<z}\frac{(c_k-z)^n}{\prod_{i\neq k}(c_k-c_i)}\, .
\end{equation}
\end{theorem}

By \eqref{eq:dvddp}, formula \eqref{eq:mainmain2} is just the expansion of \eqref{eq:mainDD2} when the nodes are distinct; the other cases are obtained by continuity in $\bfw$: the vectors $\bfw$ for which the $c_k$ are pairwise distinct are dense (only the finitely many hyperplanes $\bfw\Cdot(\bfv_k-\bfv_l)=0$ are excluded), and both sides depend continuously on $\bfw$ (the left-hand side by dominated convergence), since $t\mapsto(t-z)_-^n$ is of class $C^{n-1}$ and the nodes $c_k$ are never all equal ($S$ is full-dimensional and $\bfw\neq\mathbf{0}$). Applying Theorem~\ref{thm:mainmain} to $S=S'$, we obtain the volume of the ``frustum'' of the standard simplex, which is the simplex counterpart of the formula for the unit cube given in \cite[Theorem~1]{MarMos08}.

\begin{corollary}\label{thm:main}
For every $\bfw\in\R^n$ whose components are pairwise distinct and nonzero, and every $z\in\R$, we have
\begin{equation}\label{eq:main2}
\Vol_n(G_{\bfw,z}\cap S') ~=~ \frac{1}{n!}\,\sum_{k=0}^n\frac{(w_k-z)_{-}^n}{\prod_{i\neq k}(w_k-w_i)}\ ,
\end{equation}
where $w_0=0$.
\end{corollary}

\begin{remark}\label{rem:nterms}
\begin{enumerate}
\item[(a)] Each term of the right-hand sum in \eqref{eq:mainmain2} corresponds to a vertex lying in the interior of $G_{\bfw,z}$, i.e., to an index $k$ with $c_k<z$. Using the identity $\Vol_n(G_{\bfw,z}\cap S)=\Vol_n(S)-\Vol_n(G_{-\bfw,-z}\cap S)$ if necessary, the number of terms can always be reduced to at most $\lceil n/2\rceil$.
\item[(b)] Formula~\eqref{eq:mainmain2} is numerically delicate when some of the $c_k$ are close to each other, because of cancellations between large terms. A numerically stable evaluation is provided by the recurrence relations for B-splines (see Section~\ref{sec:Bsplines}).
\item[(c)] The volume of an arbitrary slab follows immediately: for $z_1\leqslant z_2$,
$$
\Vol_n\big(\{\bfx\in\R^n : z_1\leqslant\bfw\Cdot\bfx\leqslant z_2\}\cap S\big) ~=~ \Vol_n(G_{\bfw,z_2}\cap S)-\Vol_n(G_{\bfw,z_1}\cap S).
$$
\end{enumerate}
\end{remark}

We now present two proofs of Theorem~\ref{thm:mainmain}: an elementary combinatorial one (Section~\ref{sec:combproof}) and an analytic one (Section~\ref{sec:HGproof}). Other approaches are described in Section~\ref{sec:history}.

\subsection{A combinatorial proof}\label{sec:combproof}
This proof establishes \eqref{eq:mainmain2} for pairwise distinct $c_k$ and consists of two steps:
\begin{enumerate}
\item[(i)] an affine transformation carries $S$ onto $S'$ and $H_{\bfw,z}$ onto a hyperplane whose normal vector has only nonnegative components;
\item[(ii)] the resulting slice of $S'$ is decomposed into $n+1$ ``signed'' simplices, so that the alternating sum of their volumes is the volume of the slice.
\end{enumerate}
This is the simplex analogue of the method used for the unit cube in \cite{MarMos08}, where the decomposition was combined with the inclusion-exclusion principle over the $2^n$ vertices of the cube. For the simplex, no inclusion-exclusion is needed and only $n+1$ simplices occur. Lasserre~\cite{Las15} remarked that, since the simplex is not a Cartesian product, the canonical signed simplicial decomposition used for the cube in \cite{MarMos08} has no analogue for the simplex, so that a different approach is needed. The decomposition of Lemma~\ref{claim:AltSum} below provides such an analogue; in fact, it already appears, in a sketched form, in the geometric derivation of Dempster and Kleyle~\cite[Section~2]{DemKle68}, who obtain the volume of a slice of the standard simplex as an alternating sum of volumes of simplices by splitting regions successively into two disjoint parts, which gives a telescoping sum (their formulas (2.15)--(2.18); they speak of a principle of inclusion and exclusion). The second line of their formula (2.14) is Lemma~\ref{claim:AltSum}, up to the order of the coordinates, but they leave the identification of these simplices and the computation of their volumes to the reader. Lemmas~\ref{claim:VolSk} and \ref{claim:AltSum} supply these details for an arbitrary simplex.

\emph{Step (i).} Fix $p\in\{0,\ldots,n\}$ and consider the affine transformation $T_p\colon\R^n\to\R^n$, $\bfx\mapsto \bfx'=T_p(\bfx)$, defined by $\bfx =\bfv_p+B_p\,\bfx'$, where $B_p$ is the $n\times n$ matrix whose $j$th column ($j=1,\ldots,n$) is $\bfv_{j-1}-\bfv_p$ if $j\leqslant p$, and $\bfv_j-\bfv_p$ if $j>p$. Let also $p^*\in\argmin_{0\leqslant i\leqslant n}\{\bfw\Cdot\bfv_i\}$.

\begin{lemma}\label{claim:trS}
Let $S$ be an $n$-simplex, $\bfw\in\R^n\setminus\{\mathbf{0}\}$, $z\in\R$, and $p\in\{0,\ldots,n\}$. Then $T_p(S)=S'$, $T_p(G_{\bfw,z})=G_{\bfw',z'}$, and
$$
\frac{\Vol_n(G_{\bfw,z}\cap S)}{\Vol_n(S)} ~=~ \frac{\Vol_n(G_{\bfw',z'}\cap S')}{\Vol_n(S')}\, ,
$$
where $\bfw'=B_p^T\,\bfw$ and $z'=z-c_p$. Moreover, the multiset $\{0,w'_1,\ldots,w'_n\}$ coincides with $\{c_k-c_p:k=0,\ldots,n\}$. In particular, if $p=p^*$, then $\bfw'$ has nonnegative components.
\end{lemma}

By Lemma~\ref{claim:trS} it suffices to compute the volume of the slice $G_{\bfw',z'}\cap S'$. By the symmetry of $S'$ under permutations of the coordinates, we may permute the components of $\bfw'$ without altering this volume. Hence, choosing $p=p^*$ and assuming the $c_k$ pairwise distinct, we may assume (with $w'_0=0$) that
\begin{equation}\label{eq:wordered}
0=w'_0<w'_1<\cdots<w'_n\, .
\end{equation}

\emph{Step (ii).} For every $k\in\{0,\ldots,n\}$, consider the polyhedron $S^k=S^k_{\bfw',z'}$ defined by the following $n+1$ inequalities:
$$
\begin{cases}
-z'+\bfw'\Cdot\bfx \leqslant 0{\,},\\
x_i\leqslant 0{\,}, & \mbox{if $1\leqslant i<k$}{\,},\\
1-\mathbf{1}\Cdot\bfx \leqslant 0{\,}, & \mbox{if $k\geqslant 1$}{\,},\\
-x_i\leqslant 0{\,}, & \mbox{if $k<i\leqslant n$}{\,},
\end{cases}
$$
where $\mathbf{1}=(1,\ldots,1)$. Thus $S^0=G_{\bfw',z'}\cap[0,\infty)^n$ is the simplex cut from the nonnegative orthant by $H_{\bfw',z'}$, and for $k\geqslant 1$ the polyhedron $S^k$ is obtained from $S^0$ by adding the constraint $\mathbf{1}\Cdot\bfx\geqslant 1$, reversing the sign conditions on the first $k-1$ coordinates, and dropping the sign condition on $x_k$.

\begin{lemma}\label{claim:VolSk}
Assume \eqref{eq:wordered}, let $z'\in\R$, and let $k\in\{0,\ldots,n\}$. If $z'>w'_k$, then $S^k$ is an $n$-simplex and
$$
\Vol_n(S^k)=\frac{(z'-w'_k)^n}{n!\,\prod_{i\neq k}\abs{w'_i-w'_k}}\, ,
$$
where $i$ ranges over $\{0,\ldots,n\}\setminus\{k\}$. If $z'\leqslant w'_k$, then $\Vol_n(S^k)=0$.
\end{lemma}

\begin{lemma}\label{claim:AltSum}
Assume \eqref{eq:wordered} and let $z'\in\R$. Then
$$
\Vol_n(G_{\bfw',z'}\cap S') ~=~ \sum_{k=0}^n (-1)^k\,\Vol_n(S^k)\,.
$$
\end{lemma}

Combining Lemmas~\ref{claim:VolSk} and \ref{claim:AltSum} and taking into account the signs of the factors $w'_k-w'_i$, we obtain
\begin{equation}\label{eq:main}
\Vol_n(G_{\bfw',z'}\cap S') ~=~ \frac{1}{n!}\,\sum_{k=0}^n\frac{(w'_k-z')_{-}^n}{\prod_{i\neq k}(w'_k-w'_i)}{\,},
\end{equation}
and pulling this formula back through $T_{p^*}$ yields \eqref{eq:mainmain2}. The details are given in the Appendix; Figure~\ref{fig:decomp} shows the decomposition for $n=2$.

\begin{figure}[ht]
\centering
\begin{minipage}{0.46\textwidth}\centering
\begin{tikzpicture}[scale=3.1]
  \fill[gray!20] (0,0) -- (1.5,0) -- (0,0.75) -- cycle;
  \fill[gray!55] (1,0) -- (1.5,0) -- (0.5,0.5) -- cycle;
  \draw[thick] (0,0) -- (1,0) -- (0,1) -- cycle;
  \draw[dashed] (0,0.75) -- (1.7,-0.1);
  \node[anchor=south west] at (0.74,0.40) {\small $x_1+2x_2=\tfrac32$};
  \draw[->] (0,0) -- (1.85,0) node[right] {\small $x_1$};
  \draw[->] (0,0) -- (0,1.2) node[above] {\small $x_2$};
  \node at (0.3,0.22) {\small $G\cap S'$};
  \node at (1.42,0.25) {\small $S^1$};
  \draw[->,thin] (1.35,0.20) -- (1.16,0.07);
  \node[below] at (1,0) {\small $1$};
  \node[below] at (1.5,0) {\small $\tfrac32$};
  \node[left] at (0,1) {\small $1$};
  \node[left] at (0,0.75) {\small $\tfrac34$};
  \fill (0.5,0.5) circle (0.012);
\end{tikzpicture}
\end{minipage}\hfill
\begin{minipage}{0.5\textwidth}\setlength{\captionindent}{0pt}
\caption{The signed decomposition for $n=2$, $\bfw'=(1,2)$, and $z'=\frac32$: the slice $G_{\bfw',z'}\cap S'$ (a quadrilateral) is the triangle $S^0$ (light and dark gray together) minus the triangle $S^1$ (dark gray); $S^2$ does not occur since $z'<w'_2$.}
\label{fig:decomp}
\end{minipage}
\end{figure}
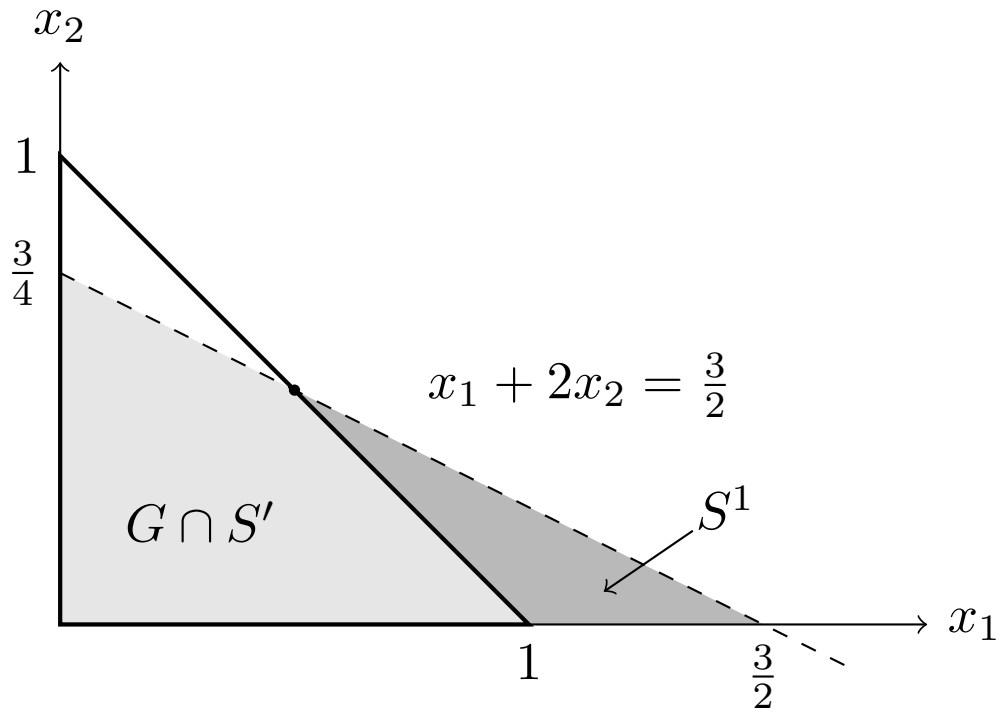

\subsection{A proof via the Hermite--Genocchi formula}\label{sec:HGproof}
Formula \eqref{eq:mainDD2} follows at once from Proposition~\ref{prop:HG}, without any assumption on the $c_k$. Indeed, the affine map $\Phi(\bfx)=\sum_{i=0}^nx_i\bfv_i$ (with $x_0=1-\sum_{i=1}^nx_i$) carries $S'$ onto $S$, multiplies volumes by $n!\Vol_n(S)$, and satisfies $\bfw\Cdot\Phi(\bfx)=\sum_{i=0}^nc_ix_i$. Applying \eqref{eq:HGf1} to $f(t)=\frac{1}{n!}(t-z)_-^n$, which is of class $C^{n-1}$ with $f^{(n-1)}(t)=(t-z)_-$ absolutely continuous and whose $n$th derivative is almost everywhere the indicator function of $(-\infty,z]$, gives \eqref{eq:mainDD2}. Conversely, since the divided difference of a $C^{n-1}$ function depends continuously on nodes that are not all equal (see, e.g., \cite{deB05}), the combinatorial proof of \eqref{eq:mainmain2} also yields \eqref{eq:mainDD2} by a limiting argument.

\subsection{Other approaches and history}\label{sec:history}
To our knowledge, the slice formula \eqref{eq:mainDD2} first appeared in divided difference form in a paper of Ali~\cite{Ali73} (1973) (the section formula is implicit in Curry and Schoenberg~\cite{CurSch66}, see Section~\ref{sec:Bsplines}); Kabe~\cite{Kab70} had earlier obtained the corresponding density for linear combinations of uniform order statistics, in expanded form, from the Hermite--Genocchi formula (see Section~\ref{sec:proba}). Ali had also studied the distribution of linear combinations of order statistics from a uniform population~\cite{Ali69}. Ali stated it for the frustum $G_{\bfw,z}\cap S'$ of the standard simplex, observed that the case of an arbitrary simplex follows by a linear change of variables, and gave the analogous formula for the frustum of the $(n-1)$-simplex $\{\mathbf{y}\in[0,1]^n:\sum_iy_i=1\}$; his proofs are probabilistic, based on characteristic functions and the inversion formula. The latter problem had been treated at the same time by Varsi~\cite{Var73}, by means of a successive dissection technique leading to an algorithm suitable for automatic computation, and Ali showed that his formula leads to Varsi's algorithm. Somewhat earlier, Dempster and Kleyle~\cite{DemKle68} had obtained the distribution of a linear form in the coordinates of a point uniformly distributed on the standard simplex---that is, the relative volume of a slice---as a finite series whose terms they identified with volumes of simplices, by a telescoping argument (successive splitting into disjoint regions) that is essentially the signed decomposition of Section~\ref{sec:combproof}; they also gave a shorter derivation based on exponential random variables (Section~\ref{sec:proba}), and noted applications to the joint distribution of several linear forms, to uniform order statistics, and to circular serial correlation coefficients. Weisberg~\cite{Wei71} obtained the distribution of linear combinations of uniform order statistics independently.

Building on the works of Ali and Varsi, Gerber~\cite{Ger81} gave a short and completely elementary derivation of the divided difference formula, which also yields the moments of the slice and extends to the faces of the simplex, in the general form
$$
\frac{\Vol_k(G_{\bfw,z}\cap S_k)}{\Vol_k(S_k)} ~=~ \dd{({\,\Cdot\,})_{-}^k}{L(\bfv_0),\ldots,L(\bfv_k)}\, ,
$$
where $S_k$ is a $k$-dimensional simplex in $\R^n$ with vertices $\bfv_0,\ldots,\bfv_k$ ($1\leqslant k\leqslant n$), $L(\bfx)=\bfw\Cdot\bfx-z$ with $L(\bfv_0),\ldots,L(\bfv_k)$ not all equal, and $G_{\bfw,z}\cap S_k$ is measured in the affine hull of $S_k$.

Theorem~\ref{thm:mainmain} was established again by Cho and Cho~\cite{ChoCho01}, apparently independently (they cite none of the earlier works), by induction on $n$, and by Lasserre~\cite{Las15} by means of the Laplace transform; Lasserre also noted that the formula of \cite{MarMos08} for the cube can be retrieved in the same way. As Lasserre pointed out, the corresponding formula for sections is already implicit in the construction of univariate B-splines by Curry and Schoenberg~\cite{CurSch66} (see Section~\ref{sec:Bsplines}), and the formula for slices follows by integration. Closed-form expressions for integrals of polynomials over simplices, using only the values at the vertices, were also given by Lasserre and Avrachenkov~\cite{LasAvr01} and are discussed in detail, in particular for powers of linear forms, by Baldoni et al.~\cite{BalBerDeLKopVer11}.

Table~\ref{tab:history} summarizes these contributions. They illustrate three different points of view: combinatorial (signed decompositions), analytic (divided differences, Laplace transform), and probabilistic or spline-theoretic (Sections~\ref{sec:proba} and \ref{sec:Bsplines}).

\begin{table}[ht]
\centering
\small
\begin{tabular}{@{}lll@{}}
\toprule
Year & Author(s) & Context and method\\
\midrule
1966 & Curry and Schoenberg~\cite{CurSch66} & B-splines as volumes of sections of a simplex\\
1968 & Dempster and Kleyle~\cite{DemKle68} & Linear forms on a uniform simplex; signed decomposition (sketched)\\
1970 & Kabe~\cite{Kab70} & Uniform order statistics; Hermite--Genocchi formula\\
1971 & Weisberg~\cite{Wei71} & Linear combinations of uniform order statistics\\
1973 & Ali~\cite{Ali73} & Divided differences; characteristic functions\\
1973 & Varsi~\cite{Var73} & Frustum of the simplex; algorithm by successive dissection\\
1981 & Gerber~\cite{Ger81} & Elementary proof; faces of any dimension; moments\\
1996 & Webb~\cite{Web96} & Central sections of the regular simplex\\
2001 & Cho and Cho~\cite{ChoCho01} & Induction on $n$, integration of truncated powers\\
2015 & Lasserre~\cite{Las15} & Laplace transform\\
2017 & Dirksen~\cite{Dir17} & Sections of the regular simplex by affine subspaces\\
\bottomrule
\end{tabular}
\caption{Some of the (often independent) derivations and uses of the volume formulas for slices and sections of simplices.}
\label{tab:history}
\end{table}

\subsection{Simplices, cubes, and Lawrence's formula}\label{sec:Lawrence}
Formula \eqref{eq:main2}, for the standard simplex $S'$, should be compared with the corresponding formula for the unit cube $[0,1]^n$~\cite[Theorem~1]{MarMos08}. For $\bfw\in\R^n$ with positive components (pairwise distinct for the first formula) and $z\in\R$, the two formulas read
\begin{align*}
\Vol_n(G_{\bfw,z}\cap S') &~=~ \frac{1}{n!}\sum_{\bfv}\frac{(z-\bfw\Cdot\bfv)_+^n}{\prod_{\mathbf{u}\sim\bfv}\bfw\Cdot(\mathbf{u}-\bfv)}\, ,\qquad \bfv\in\{\mathbf{0},\mathbf{e}_1,\ldots,\mathbf{e}_n\},\\
\Vol_n(G_{\bfw,z}\cap [0,1]^n) &~=~ \frac{1}{n!}\sum_{\bfv}\frac{(z-\bfw\Cdot\bfv)_+^n}{\prod_{\mathbf{u}\sim\bfv}\bfw\Cdot(\mathbf{u}-\bfv)}\, ,\qquad \bfv\in\{0,1\}^n,
\end{align*}
where $\mathbf{u}\sim\bfv$ means that $\mathbf{u}$ runs over the $n$ vertices adjacent to $\bfv$. The second formula was also obtained by Barrow and Smith~\cite{BarSmi79}, who observed that it is a spline of degree $n$ in $z$ and referred to Curry and Schoenberg for the relation between splines and volumes. (The first line is \eqref{eq:main2}; in the second, the denominator at the vertex $\bfv=\mathbf{1}_K$ (the indicator vector of $K\subseteq\{1,\ldots,n\}$) is $(-1)^{\abs{K}}\prod_iw_i$, which gives the inclusion-exclusion formula of \cite{MarMos08}.) In both cases the volume is a sum, over the vertices $\bfv$ of the body lying in $G_{\bfw,z}$, of $(z-\bfw\Cdot\bfv)^n$ divided by $n!$ and by the product of the increments of the linear form along the $n$ edges issuing from $\bfv$.

Both formulas are special cases of a general formula due to Lawrence~\cite{Law91} for the volume of a simple polytope $P$: if $f$ is an affine function that is not constant along any edge of $P$ and, for each vertex $\bfv$ of $P$, $\mathbf{e}_1(\bfv),\ldots,\mathbf{e}_n(\bfv)$ are vectors along the $n$ edges issuing from $\bfv$, then
$$
\Vol_n(P)~=~\frac{1}{n!}\sum_{\bfv}\frac{f(\bfv)^n\,\abs{\det[\mathbf{e}_1(\bfv)\cdots\mathbf{e}_n(\bfv)]}}{\prod_{i=1}^n\big(f(\bfv)-f(\bfv+\mathbf{e}_i(\bfv))\big)}\, ;
$$
this is itself a signed decomposition of $P$ into simplicial cones. Applying Lawrence's formula to the slice $P=G_{\bfw,z}\cap S$, which is simple for $z\notin\{c_0,\ldots,c_n\}$, with $f(\bfx)=z-\bfw\Cdot\bfx$ (as a limit of affine functions $f_\varepsilon=f+\varepsilon g$ with $g$ linear and generic), the contributions of the vertices of $P$ lying on $H_{\bfw,z}$ vanish (their numerators are $O(\varepsilon^n)$, while the increments of $f_\varepsilon$ along the $n-1$ edges of $P$ in $H_{\bfw,z}$ are exactly of order $\varepsilon$), and one recovers exactly \eqref{eq:mainmain2}; for the cube, Lawrence~\cite[Section~2]{Law91} himself derived in this way the formula of Barrow and Smith, that is, the formula of \cite{MarMos08}.

\section{Sections}\label{sec:sections}

\subsection{The formula}
A hyperplane $H_{\bfw,z}$ meets $S$ if and only if $c_{\min}\leqslant z\leqslant c_{\max}$, because the image of $S$ under the linear form $\bfx\mapsto\bfw\Cdot\bfx$ is the interval $[c_{\min},c_{\max}]$. The $(n-1)$-dimensional volume of the section is obtained by differentiating Theorem~\ref{thm:mainmain} with respect to $z$.

\begin{theorem}\label{thm:mainDDSec}
Let $\bfv_0,\ldots,\bfv_n$ be the vertices of an $n$-simplex $S$ and let $\bfw\in\R^n\setminus\{\mathbf{0}\}$. For every $z\in\R\setminus\{c_0,\ldots,c_n\}$, and for every $z\in\R$ if $n\geqslant 2$ and the numbers $c_0,\ldots,c_n$ are pairwise distinct, we have
\begin{equation}\label{eq:secDD}
\begin{aligned}
\frac{\Vol_{n-1}(H_{\bfw,z}\cap S)}{\Vol_n(S)}
&~=~ -n\,\|\bfw\|_2\,\dd{({\,\Cdot\,}-z)_{-}^{n-1}}{c_0,\ldots,c_n}\\
&~=~ n\,\|\bfw\|_2\,\dd{({\,\Cdot\,}-z)_{+}^{n-1}}{c_0,\ldots,c_n}.
\end{aligned}
\end{equation}
If, in addition, the numbers $c_0,\ldots,c_n$ are pairwise distinct, then
\begin{equation}\label{eq:secSum}
\frac{\Vol_{n-1}(H_{\bfw,z}\cap S)}{\Vol_n(S)}
~=~ -n\,\|\bfw\|_2\,\sum_{k\,:\,c_k<z}\frac{(c_k-z)^{n-1}}{\prod_{i\neq k}(c_k-c_i)}
~=~ n\,\|\bfw\|_2\,\sum_{k\,:\,c_k>z}\frac{(c_k-z)^{n-1}}{\prod_{i\neq k}(c_k-c_i)}\, .
\end{equation}
\end{theorem}

As in Remark~\ref{rem:nterms}, one of the two sums in \eqref{eq:secSum} always has at most $\lceil n/2\rceil$ terms. In terms of B-splines, Theorem~\ref{thm:mainDDSec} is exactly the geometric interpretation of B-splines due to Curry and Schoenberg~\cite{CurSch66}; see Section~\ref{sec:Bsplines}. Formulas of this type are the starting point of most works on extremal sections (Section~\ref{sec:extremal}).

\begin{example}\label{ex:Webb}
Let $S$ be a regular $n$-simplex with edge length $a$ ($n\geqslant 2$), and let $H$ be the hyperplane through $\bfv_2,\ldots,\bfv_n$ and the midpoint of $[\bfv_0,\bfv_1]$; it contains the centroid of $S$. With $\bfw=\bfv_1-\bfv_0$ we have $\|\bfw\|_2=a$ and, after a translation, $c_0=-b$, $c_1=b$, $c_2=\cdots=c_n=0$ with $b=a^2/2$, and $H=H_{\bfw,0}$. For $0<z<b$ the function $(t-z)_+^{n-1}$ vanishes near every node except $b$, so that, by the second form of \eqref{eq:secDD} and the observation following \eqref{eq:dvddp}, only the term of the simple node $b$ survives:
$$
\frac{\Vol_{n-1}(H_{\bfw,z}\cap S)}{\Vol_n(S)} ~=~ n\,a\,\frac{(b-z)^{n-1}}{b^{n-1}\cdot 2b}\, .
$$
Letting $z\to 0$ (the section volume is continuous in $z$ on $(c_{\min},c_{\max})$, as shown in the proof of Theorem~\ref{thm:mainDDSec}) and using $\Vol_n(S)=\sqrt{n+1}\,a^n/(n!\,2^{n/2})$, we obtain $\Vol_{n-1}(H\cap S)=n\Vol_n(S)/a$ (as can also be seen by splitting $S$ along $H$ into two pyramids of height $a/2$ over $H\cap S$), that is, $\Vol_{n-1}(H\cap S)=\sqrt{n+1}\,a^{n-1}/((n-1)!\,2^{n/2})$. By Webb's theorem (Section~\ref{sec:extremal}), this is the largest volume of a section of $S$ through its centroid.
\end{example}

\subsection{Medial sections}
A hyperplane $H_{\bfw,z}$ is said to be \emph{medial} for an $n$-simplex $S$ if all the vertices of $S$ lie at the same distance from $H_{\bfw,z}$; the section $H_{\bfw,z}\cap S$ is then called a \emph{medial section} of $S$. Talata~\cite{Tal03} provided an explicit formula for the square of the volume of a medial section as a polynomial function of the squared edge lengths of $S$ (see Yetter~\cite{Yet99} for the three-dimensional case); it is the analogue, for medial sections, of the Cayley--Menger determinant, which expresses $\Vol_n(S)^2$ through the squared edge lengths of $S$ and reduces to Heron's formula for $n=2$ (see, e.g., \cite{Blu70}). Yetter~\cite{Yet10} showed that any choice of $r$ vertices of $S$ ($1\leqslant r\leqslant n$) determines a unique medial hyperplane separating the chosen $r$ vertices from the remaining $s=n+1-r$ vertices; this hyperplane is called an \emph{$(r,s)$-medial hyperplane} and the corresponding section an \emph{$(r,s)$-medial section} of $S$. He showed that the ratio of the sum of the squared volumes of the $(r,s)$-medial sections to the sum of the squared volumes of the $(\rho,\sigma)$-medial sections depends only on $n$, $r$, and $\rho$; as a corollary, the sum of the squared areas of the three medial parallelograms of any tetrahedron is one quarter of the sum of the squared areas of its four facets.

Talata also treated more general ``medial'' affine subspaces of lower dimension, associated with partitions of the vertex set into more than two classes. The volume of a medial section of an arbitrary simplex admits the following simple expression; the form \eqref{eq:medial1} is new. For $n-1$ vectors $\mathbf{u}_1,\ldots,\mathbf{u}_{n-1}\in\R^n$, we denote by $\mathbf{u}_1\times\cdots\times\mathbf{u}_{n-1}$ their generalized cross product, i.e., the unique vector $\bfw\in\R^n$ such that $\bfw\Cdot\mathbf{y}=\det[\mathbf{u}_1\,\cdots\,\mathbf{u}_{n-1}\,\mathbf{y}]$ for all $\mathbf{y}\in\R^n$. Recall that $\|\mathbf{u}_1\times\cdots\times\mathbf{u}_{n-1}\|_2$ is the $(n-1)$-dimensional volume of the parallelotope spanned by $\mathbf{u}_1,\ldots,\mathbf{u}_{n-1}$.

\begin{proposition}\label{prop:MedSect}
Let $S$ be an $n$-simplex with vertices $\bfv_0,\ldots,\bfv_n$, let $1\leqslant r\leqslant n$, and let $H$ be the $(r,n+1-r)$-medial hyperplane separating $\bfv_0,\ldots,\bfv_{r-1}$ from $\bfv_r,\ldots,\bfv_n$. Let $D$ be the common distance from the vertices of $S$ to $H$. Then
\begin{equation}\label{eq:medial1}
\Vol_{n-1}(H\cap S) ~=~ \binom{n}{r}\,\frac{r}{2^n\, D}\,\Vol_n(S)\, .
\end{equation}
Moreover, $H=H_{\bfw,z}$, where
$$
\bfw ~=~ (\bfv_1-\bfv_0)\times\cdots\times(\bfv_{r-1}-\bfv_0)\times(\bfv_r-\bfv_n)\times\cdots\times(\bfv_{n-1}-\bfv_n)
$$
and $z=\frac{1}{2}\,\bfw\Cdot(\bfv_0+\bfv_n)$. With this choice of $\bfw$ we have $D=n!\,\Vol_n(S)/(2\,\|\bfw\|_2)$ and
\begin{equation}\label{eq:medial2}
\Vol_{n-1}(H\cap S) ~=~ \binom{n}{r}\,\frac{r\, \|\bfw\|_2}{n!\, 2^{n-1}}\, .
\end{equation}
\end{proposition}

\begin{proof}
\emph{The hyperplane.} Let $\mathbf{u}_1,\ldots,\mathbf{u}_{n-1}$ denote the $n-1$ vectors in the definition of $\bfw$. Since $\bfv_j-\bfv_0=(\bfv_j-\bfv_n)+(\bfv_n-\bfv_0)$, elementary column operations and \eqref{eq:volS} give
\begin{equation}\label{eq:detmed}
\bfw\Cdot(\bfv_n-\bfv_0) ~=~ \det[\mathbf{u}_1\,\cdots\,\mathbf{u}_{n-1}\ \ \bfv_n-\bfv_0] ~=~ \det[\bfv_1-\bfv_0\,\cdots\,\bfv_n-\bfv_0] ~=~ \pm\, n!\,\Vol_n(S)\, .
\end{equation}
Thus $\bfw\neq\mathbf{0}$. Since $\bfw$ is orthogonal to every $\mathbf{u}_i$, we have $c_0=\cdots=c_{r-1}$ and $c_r=\cdots=c_n$, and $c_0\neq c_n$ by \eqref{eq:detmed}. Hence $H_{\bfw,z}$, with $z=\frac12(c_0+c_n)$, is a medial hyperplane separating the two groups of vertices; conversely, any such hyperplane has a normal vector orthogonal to all the $\mathbf{u}_i$, so that it coincides with $H_{\bfw,z}$ (compare \cite[Proposition~5]{Yet10}). The common distance is $D=\abs{c_n-c_0}/(2\|\bfw\|_2)=n!\Vol_n(S)/(2\|\bfw\|_2)$ by \eqref{eq:detmed}.

\emph{The volume.} Let $s=n+1-r$ and let $E_1$ and $E_2$ be the faces of $S$ spanned by $\bfv_0,\ldots,\bfv_{r-1}$ and by $\bfv_r,\ldots,\bfv_n$. Every point $\bfx$ of $S$ can be written $(1-t)\mathbf{p}+t\mathbf{q}$ with $\mathbf{p}\in E_1$, $\mathbf{q}\in E_2$, and $t\in[0,1]$, where $t$ is the sum of the barycentric coordinates of $\bfx$ of index $\geqslant r$, and then $\bfw\Cdot\bfx=(1-t)c_0+tc_n$. Hence the section $\Sigma_t$ of $S$ at level $(1-t)c_0+tc_n$ is $(1-t)E_1+tE_2$, the image of $E_1\times E_2$ under $(\mathbf{p},\mathbf{q})\mapsto(1-t)\mathbf{p}+t\mathbf{q}$. For $0<t<1$, this affine map is injective, because the edge vectors of $E_1$ and $E_2$ are linearly independent, and its Jacobian is proportional to $(1-t)^{r-1}t^{s-1}$; thus $\Vol_{n-1}(\Sigma_t)=2^{n-1}(1-t)^{r-1}t^{s-1}\Vol_{n-1}(H\cap S)$. Since consecutive levels $t$ and $t+dt$ are at distance $2D\,dt$, Cavalieri's principle gives
$$
\Vol_n(S) ~=~ 2D\int_0^1\Vol_{n-1}(\Sigma_t)\,dt ~=~ 2^nD\,\frac{(r-1)!\,(s-1)!}{n!}\,\Vol_{n-1}(H\cap S)\, ,
$$
which is \eqref{eq:medial1}; \eqref{eq:medial2} follows by substituting the value of $D$.
\end{proof}

In the language of Theorem~\ref{thm:mainDDSec}, the proof shows that when the nodes take only two values, $c_0$ with multiplicity $r$ and $c_n$ with multiplicity $s$, the B-spline $M(\,\cdot\mid c_0,\ldots,c_n)$ of Section~\ref{sec:Bsplines} is a multiple of a Bernstein basis polynomial (a beta density); \eqref{eq:medial1} amounts to its value at the midpoint. This value can also be obtained by evaluating the divided difference in \eqref{eq:secDD} directly, which is how \eqref{eq:medial1} was first derived; this computation is given in the Appendix.

\begin{figure}[ht]
\centering
\begin{minipage}{0.36\textwidth}\centering
\begin{tikzpicture}[scale=0.75]
  \coordinate (v0) at (0,0);
  \coordinate (v1) at (4.2,0.4);
  \coordinate (v2) at (1.7,3.4);
  \coordinate (v3) at (2.9,-1.3);
  \coordinate (m02) at ($(v0)!0.5!(v2)$);
  \coordinate (m03) at ($(v0)!0.5!(v3)$);
  \coordinate (m12) at ($(v1)!0.5!(v2)$);
  \coordinate (m13) at ($(v1)!0.5!(v3)$);
  \fill[gray!30] (m02) -- (m12) -- (m13) -- (m03) -- cycle;
  \draw[thick] (v0) -- (v2) -- (v1) -- (v3) -- cycle;
  \draw[thick] (v2) -- (v3);
  \draw[thick,dashed] (v0) -- (v1);
  \draw (m02) -- (m12) -- (m13) -- (m03) -- cycle;
  \node[left] at (v0) {$\bfv_0$};
  \node[right] at (v1) {$\bfv_1$};
  \node[above] at (v2) {$\bfv_2$};
  \node[below] at (v3) {$\bfv_3$};
  \foreach \p in {m02,m03,m12,m13} \fill (\p) circle (0.04);
\end{tikzpicture}
\end{minipage}\hfill
\begin{minipage}{0.6\textwidth}\setlength{\captionindent}{0pt}
\caption{A $(2,2)$-medial section of a tetrahedron: the medial parallelogram whose vertices are the midpoints of the four edges joining $\{\bfv_0,\bfv_1\}$ to $\{\bfv_2,\bfv_3\}$. Its sides are parallel to $\bfv_1-\bfv_0$ and $\bfv_3-\bfv_2$, with half their lengths.}
\label{fig:medial}
\end{minipage}
\end{figure}
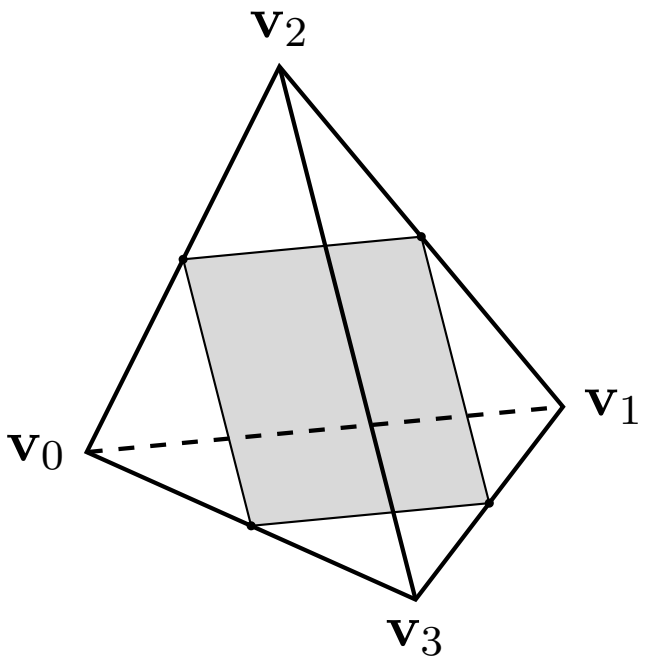

Formula \eqref{eq:medial2} is equivalent to Talata's formula~\cite[Theorem~1]{Tal03}: indeed, $\|\bfw\|_2^2$ is the Gram determinant of $\mathbf{u}_1,\ldots,\mathbf{u}_{n-1}$, which can be expressed through the squared edge lengths of $S$, and Talata's formula is obtained in this way. His proof rests on the observation that the medial section is the set $\frac{1}{2}(E_1+E_2)$ of midpoints of segments joining the face $E_1$ spanned by $\bfv_0,\ldots,\bfv_{r-1}$ to the opposite face $E_2$ spanned by $\bfv_r,\ldots,\bfv_n$ (Figure~\ref{fig:medial}); this set is an affine image of the product of an $(r-1)$-simplex and an $(n-r)$-simplex, which yields another proof of \eqref{eq:medial2}. The proof given above combines this observation with Cavalieri's principle, which avoids computing any Gram determinant.

\begin{remark}\label{rem:medialgen}
(i) The proof gives all the sections parallel to a medial hyperplane: $\Vol_{n-1}(\Sigma_t)=2^{n-1}(1-t)^{r-1}t^{s-1}\Vol_{n-1}(H\cap S)$ for $0\leqslant t\leqslant 1$. In particular, the largest of them is obtained for $t=(s-1)/(n-1)$ (a facet if $r=1$ or $s=1$), and it is the medial section if and only if $r=s$. Integrating, the relative volume of the corresponding slices is a regularized incomplete beta function; in this form it was computed by Farber~\cite[Lemma~1]{Far08} in a study of random linkages.

(ii) The same argument, with the Dirichlet integral in place of the beta integral, applies to a partition of the vertex set into $m\geqslant 2$ classes $R_1,\ldots,R_m$ spanning faces $E_1,\ldots,E_m$: the fibres $\sum_jt_jE_j$ ($t_j\geqslant 0$, $\sum_jt_j=1$) of the map $\bfx\mapsto(\lambda_{R_1}(\bfx),\ldots,\lambda_{R_m}(\bfx))$, where $\lambda_{R_j}$ is the sum of the barycentric coordinates over $R_j$, have $(n-m+1)$-volumes proportional to $\prod_jt_j^{\abs{R_j}-1}$ (compare Talata's lower-dimensional medial sections~\cite{Tal03}).
\end{remark}

\begin{remark}
Since $\binom{n}{r}r=n\binom{n-1}{r-1}$ is invariant under $r\mapsto n+1-r$, formula \eqref{eq:medial1} is symmetric in the two groups of vertices. For $r=1$, the section is the homothetic image, with ratio $1/2$, of the facet opposite to $\bfv_0$, and \eqref{eq:medial2} gives $2^{-(n-1)}$ times the $(n-1)$-volume of that facet. For $n=3$ and $r=2$, \eqref{eq:medial2} gives the area $\frac{1}{4}\|(\bfv_1-\bfv_0)\times(\bfv_2-\bfv_3)\|_2$ of a medial parallelogram of a tetrahedron, which is Yetter's formula~\cite{Yet99} in vector form.
\end{remark}

The vector $\bfw$ of Proposition~\ref{prop:MedSect} has a simple expression in terms of the facets of $S$, which turns \eqref{eq:medial1} into a formula that is linear in the chosen set of vertices. For $k=0,\ldots,n$, let $F_k$ denote the facet of $S$ opposite to $\bfv_k$ and $\mathbf{n}_k$ its \emph{area vector}, i.e., the outer normal vector to $F_k$ of length $\Vol_{n-1}(F_k)$. For a nonempty proper subset $R$ of $\{0,\ldots,n\}$, let $H_R$ be the medial hyperplane separating the vertices $\bfv_k$, $k\in R$, from the other ones.

\begin{corollary}\label{cor:vecmed}
With this notation, if $\abs{R}=r$, then
\begin{equation}\label{eq:medialvec}
\Vol_{n-1}(H_R\cap S) ~=~ \binom{n-1}{r-1}\,\frac{1}{2^{n-1}}\,\Big\|\sum_{k\in R}\mathbf{n}_k\Big\|_2\, .
\end{equation}
Consequently, for every $r\in\{1,\ldots,n\}$,
\begin{equation}\label{eq:Yetter}
\sum_{\abs{R}=r}\Vol_{n-1}(H_R\cap S)^2 ~=~ \binom{n-1}{r-1}^3\,\frac{1}{4^{n-1}}\,\sum_{k=0}^n\Vol_{n-1}(F_k)^2\, .
\end{equation}
\end{corollary}

\begin{proof}
Let $\lambda_0,\ldots,\lambda_n$ be the barycentric coordinates with respect to $S$. The affine function $\lambda_k$ vanishes on $F_k$ and equals $1$ at $\bfv_k$, at distance $n\Vol_n(S)/\Vol_{n-1}(F_k)$ from $F_k$; hence $\nabla\lambda_k=-\mathbf{n}_k/(n\Vol_n(S))$. In particular, $\sum_k\lambda_k=1$ gives Minkowski's relation $\sum_k\mathbf{n}_k=\mathbf{0}$. Set $\lambda_R=\sum_{k\in R}\lambda_k$ and $\mathbf{n}_R=\sum_{k\in R}\mathbf{n}_k$. Then $\lambda_R$ equals $1$ on the face spanned by the $\bfv_k$, $k\in R$, and $0$ on the opposite face, so that $H_R=\{\lambda_R=\frac12\}$ and, if $D$ denotes the common distance from the vertices to $H_R$, the distance between these two faces is $2D=1/\|\nabla\lambda_R\|_2=n\Vol_n(S)/\|\mathbf{n}_R\|_2$. Substituting into \eqref{eq:medial1} and using $r\binom{n}{r}=n\binom{n-1}{r-1}$ gives \eqref{eq:medialvec}. Next, each index $k$ belongs to $\binom{n}{r-1}$ sets $R$ of size $r$, and each pair $j\neq k$ to $\binom{n-1}{r-2}$ of them; since $\sum_{j\neq k}\mathbf{n}_j\Cdot\mathbf{n}_k=\|\sum_k\mathbf{n}_k\|_2^2-\sum_k\|\mathbf{n}_k\|_2^2=-\sum_k\|\mathbf{n}_k\|_2^2$, we get
$$
\sum_{\abs{R}=r}\|\mathbf{n}_R\|_2^2 ~=~ \Big[\binom{n}{r-1}-\binom{n-1}{r-2}\Big]\sum_k\|\mathbf{n}_k\|_2^2 ~=~ \binom{n-1}{r-1}\sum_k\Vol_{n-1}(F_k)^2\, ,
$$
and \eqref{eq:Yetter} follows from \eqref{eq:medialvec}.
\end{proof}

Comparing with \eqref{eq:medial2}, we see that $\bfw=\pm(n-1)!\,\mathbf{n}_R$ when $R=\{0,\ldots,r-1\}$. Formula~\eqref{eq:Yetter} is Yetter's theorem~\cite{Yet10}, whose proof relies on Talata's determinantal formula; here it comes with the explicit value $\binom{n-1}{r-1}^3/\binom{n-1}{\rho-1}^3$ of the ratio of the sums of $\Vol_{n-1}(H_R\cap S)^2$ over all $R$ with $\abs{R}=r$ and $\abs{R}=\rho$, respectively. Since $H_R=H_{R^c}$, each $(r,n+1-r)$-medial section occurs once in \eqref{eq:Yetter} if $2r\neq n+1$ and twice if $2r=n+1$; for the ratio of the sums over the medial \emph{sections} themselves, this value must therefore be halved if $2r=n+1$ and doubled if $2\rho=n+1$ (for $n=3$, $r=2$, and $\rho=1$, this gives Yetter's factor $4$). For $n=3$ and $r=2$, \eqref{eq:medialvec} says that the area of a medial parallelogram is half the length of the sum of the area vectors of two facets, and \eqref{eq:Yetter} gives back Yetter's relation for the tetrahedron; this vector argument is essentially that of Crane and Yetter~\cite{CraYet20}, who also mention McConnell's equivalent ``pseudofaces''. For $r=2$ and arbitrary $n$, the identity behind \eqref{eq:medialvec} appears, in the language of geometric algebra, in Havel~\cite[Section~7]{Hav24}. We have not found \eqref{eq:medialvec} for general $r$, nor the resulting short proof of \eqref{eq:Yetter}, in the literature.

Since $\sum_k[\mathbf{0},\mathbf{n}_k]$ is the projection body of $S$, whose vertices are the points $\mathbf{n}_R$ (every $\mathbf{n}_R$ is a vertex, because $\sum_k\mathbf{n}_k=\mathbf{0}$ is the only linear relation among the $\mathbf{n}_k$), formula \eqref{eq:medialvec} also links medial sections to the largest hyperplane projections of $S$, which are attained in the directions of these vertices~\cite[Satz~2]{WeiMar84}. For the regular simplex, $\|\mathbf{n}_R\|_2^2=r(n+1-r)F^2/n$, where $F$ is the volume of a facet~\cite[p.~165]{WeiMar84}; for odd $n$ and $r=(n+1)/2$, $H_R$ passes through the centroid, and \eqref{eq:medialvec} shows that this central section is only slightly larger than the minimal one, $(n/(n+1))^{n-1}F$ (Ambrus and G\'argy\'an; see Section~\ref{sec:extremal}): the ratio is $1.026$ for $n=3$ and tends to $e/\sqrt{2\pi}\approx 1.084$.

Formula \eqref{eq:medialvec} also shows how large a medial section can be compared with the facets. For $n\geqslant 2$, set
$$
\mu_n ~=~ \max_{1\leqslant r\leqslant n}\binom{n-1}{r-1}\frac{\min\{r,n+1-r\}}{2^{n-1}}\, .
$$

\begin{corollary}\label{cor:medfacet}
For every $n$-simplex $S$ and every medial hyperplane $H$, we have $\Vol_{n-1}(H\cap S)\leqslant\mu_n\max_k\Vol_{n-1}(F_k)$, and the constant $\mu_n$ cannot be improved; for $n\geqslant 3$ the inequality is strict. Moreover, $\mu_2=\frac12$, $\mu_3=1$, $\mu_4=\frac34$, $\mu_5=\frac98$, $\mu_6=\frac{15}{16}$, $\mu_n>1$ for $n\geqslant 7$, and $\mu_n\sim\sqrt{n/(2\pi)}$ as $n\to\infty$. In particular, there are $n$-simplices with a medial section larger than all their facets if and only if $n=5$ or $n\geqslant 7$.
\end{corollary}

\begin{proof}
Let $H=H_R$ with $\abs{R}=r$ and $s=n+1-r$. Since $\mathbf{n}_R=-\mathbf{n}_{R^c}$ by Minkowski's relation, $\|\mathbf{n}_R\|_2\leqslant\min\{r,s\}\max_k\|\mathbf{n}_k\|_2$, and the inequality follows from \eqref{eq:medialvec}. For the sharpness, let $r\leqslant s$ (since $H_R=H_{R^c}$), fix a unit vector $\mathbf{u}$, and, for small $\varepsilon>0$, let $\mathbf{u}_k=\mathbf{u}+\varepsilon\mathbf{a}_k$ for $k\in R$ and $\mathbf{u}_k=-\frac{r}{s}\mathbf{u}+\varepsilon\mathbf{a}_k$ for $k\notin R$, where $\sum_k\mathbf{a}_k=\mathbf{0}$ and the $\mathbf{a}_k$ are chosen generically, so that any $n$ of the $\mathbf{u}_k$ are linearly independent. Then $\sum_k\mathbf{u}_k=\mathbf{0}$ is the only linear relation among the $\mathbf{u}_k$, the $\mathbf{u}_k$ positively span $\R^n$, and $S_\varepsilon=\{\bfx:\mathbf{u}_k\Cdot\bfx\leqslant 1,\ k=0,\ldots,n\}$ is a bounded $n$-simplex containing $\mathbf{0}$; its area vectors are positive multiples $t_k\mathbf{u}_k$, and Minkowski's relation $\sum_kt_k\mathbf{u}_k=\mathbf{0}$ shows that they are all proportional to the $\mathbf{u}_k$ with the same factor. As $\varepsilon\to 0$, the ratio $\|\mathbf{n}_R\|_2/\max_k\|\mathbf{n}_k\|_2$ tends to $r$ (here $r\leqslant s$ is used: $\|\mathbf{u}_k\|_2\to r/s\leqslant 1$ for $k\notin R$).

Let $g(r)=\binom{n-1}{r-1}\min\{r,n+1-r\}$, so that $\mu_n=\max_rg(r)/2^{n-1}$. For $n\geqslant 3$ the inequality is strict: if $g(r)<\max g$, this is clear; otherwise $\min\{r,s\}\geqslant 2$ (since $g(1)=g(n)=1<g(2)$), and equality in $\|\mathbf{n}_R\|_2\leqslant\min\{r,s\}\max_k\|\mathbf{n}_k\|_2$, applied to the smaller of $R$ and $R^c$, would force two area vectors to coincide (equality case of the triangle inequality), which is impossible since distinct facets have distinct outer normals. Finally, $g$ satisfies $g(r)=g(n+1-r)$ and is nondecreasing for $r\leqslant(n+1)/2$, which gives the closed forms
$$
\mu_{2m}~=~\frac{m}{4^m}\binom{2m}{m}\, ,\qquad \mu_{2m-1}~=~\frac{2m}{2m-1}\,\mu_{2m}\, .
$$
Hence $\mu_{2m+2}/\mu_{2m}=(2m+1)/(2m)>1$ and $\mu_{2m-1}>\mu_{2m}$; together with $\mu_3=1$, $\mu_5=\frac98$, $\mu_6=\frac{15}{16}$, and $\mu_8=\frac{35}{32}$, this gives the stated values and inequalities, and Wallis' formula gives $\mu_{2m}\sim\sqrt{m/\pi}$.
\end{proof}

For $n=5$ this gives another example of a simplex with a section larger than all its facets (Walkup~\cite{Wal68}), and the growth of $\mu_n$ gives a quantitative form of Walkup's observation that the ratio of the largest section to the largest facet is unbounded (Section~\ref{sec:extremal}).

\subsection{Maximal sections in a prescribed direction}\label{sec:max}
Given an $n$-simplex $S$ and a nonzero vector $\bfw\in\R^n$, consider the \emph{parallel section function}
$$
\varphi(z) ~=~ \Vol_{n-1}(H_{\bfw,z}\cap S)\qquad (z\in\R).
$$
Finding the values of $z$ that maximize $\varphi$ is a classical problem in convex geometry: the function $\mathbf{u}\mapsto\max_t\Vol_{n-1}(K\cap H_{\mathbf{u},t})$ ($\mathbf{u}$ a unit vector) is the radial function of the \emph{cross-section body} of a convex body $K$, introduced by Martini (see \cite{Mar89,MakMar96}). Using Ali's formula~\cite{Ali73}, Makai and Martini~\cite[Example~11.3]{MakMar98} showed that the cross-section body of a regular tetrahedron is a cube; Theorem~\ref{thm:max3} below makes their computation explicit (Remark~\ref{rem:cube}).

By Brunn's concavity principle, $\varphi^{1/(n-1)}$ is concave on $[c_{\min},c_{\max}]$, so that the set of maximizers is an interval. Combined with the equality case of the Brunn--Minkowski inequality and with Theorem~\ref{thm:mainDDSec}, this gives the following characterization (the proof is given in the Appendix; the uniqueness is presumably known in the spline literature, but we have not found it stated for simplices).

\begin{proposition}\label{prop:maxgeneral}
Let $n\geqslant 2$. The function $\varphi^{1/(n-1)}$ is concave on $[c_{\min},c_{\max}]$ and $\varphi$ vanishes outside this interval. Moreover, $\varphi$ attains its maximum at a unique point $z^*$. If $n\geqslant 3$ and the numbers $c_0,\ldots,c_n$ are pairwise distinct, then $\varphi$ is of class $C^{n-2}$ on $\R$ and $z^*$ lies in the open interval $(c_{\min},c_{\max})$ and is the unique solution in $(c_{\min},c_{\max})$ of
$$
\dd{({\,\Cdot\,}-z)_{-}^{n-2}}{c_0,\ldots,c_n} ~=~ 0\, .
$$
\end{proposition}

For $n=3$ this condition can be solved explicitly.

\begin{theorem}\label{thm:max3}
Let $S$ be a tetrahedron and let $\bfw\in\R^3$ be such that the numbers $\bfw\Cdot\bfv_0,\ldots,\bfw\Cdot\bfv_3$ are pairwise distinct. Denote these numbers in increasing order (renumbering the vertices accordingly) by $c_0<c_1<c_2<c_3$ and set $\sigma=c_2+c_3-c_0-c_1$. Then $\varphi(z)=\Vol_2(H_{\bfw,z}\cap S)$ attains its maximum at the unique point
$$
z^* ~=~ \frac{c_2\, c_3-c_0\, c_1}{\sigma}\, ,
$$
which satisfies $c_1< z^*< c_2$. Moreover,
$$
\Vol_2(H_{\bfw,z^*}\cap S) ~=~ 3\,\Vol_3(S)\,\frac{\|\bfw\|_2}{\sigma}\, .
$$
\end{theorem}

\begin{proof}
Let $A=3\,\|\bfw\|_2\Vol_3(S)$ and, for $j\in\{0,1\}$, let $P_j=\prod_{i\neq j}(c_j-c_i)$, so that $P_0<0<P_1$. By \eqref{eq:secSum}, on $[c_1,c_2]$ we have
$$
\varphi(z) ~=~ A\left(\frac{(z-c_0)^2}{\abs{P_0}}-\frac{(z-c_1)^2}{P_1}\right).
$$
A direct computation gives
$$
z^*-c_0=\frac{(c_2-c_0)(c_3-c_0)}{\sigma}\, ,\qquad z^*-c_1=\frac{(c_2-c_1)(c_3-c_1)}{\sigma}\, ,\qquad c_2-z^*=\frac{(c_2-c_0)(c_2-c_1)}{\sigma}\, .
$$
Hence $c_1<z^*<c_2$ and
$$
\frac{z^*-c_0}{\abs{P_0}} ~=~ \frac{z^*-c_1}{P_1} ~=~ \frac{1}{(c_1-c_0)\,\sigma}\, .
$$
The first equality says that $\varphi'(z^*)=0$. Since $\varphi$ is of class $C^1$ and $\varphi^{1/2}$ is concave and positive on $(c_0,c_3)$ (Proposition~\ref{prop:maxgeneral}), $z^*$ is the unique maximizer of $\varphi$. Finally, denoting by $\kappa=1/((c_1-c_0)\sigma)$ this common value, we get $\varphi(z^*)=A\kappa\big[(z^*-c_0)-(z^*-c_1)\big]=A\kappa(c_1-c_0)=A/\sigma$.
\end{proof}

Note that $z^*$ is the unique solution of $(z-c_0)(z-c_1)=(z-c_2)(z-c_3)$, since the difference of the two sides is $\sigma z-(c_2c_3-c_0c_1)$: in the scale of $\bfw$, the maximal section is the one for which the products of the distances to the two lower vertices and to the two upper vertices are equal. In the limiting case $c_0=c_1$, $c_2=c_3$, the maximal section is a medial parallelogram, in agreement with Proposition~\ref{prop:MedSect}.

\begin{remark}\label{rem:cube}
Theorem~\ref{thm:max3} gives a short derivation of the result of Makai and Martini mentioned above. Let $S$ be the regular tetrahedron with vertices $(1,1,1)$, $(1,-1,-1)$, $(-1,1,-1)$, $(-1,-1,1)$, so that $\Vol_3(S)=8/3$, and let $\bfw$ be a unit vector. The four numbers $c_k$ sum to $0$, and the sum of any two of them is of the form $\pm 2w_i$; hence $\sigma=2(c_2+c_3)=4\|\bfw\|_\infty$ and the maximal section orthogonal to $\bfw$ has area $8/\sigma=2/\|\bfw\|_\infty$. This is the radial function of the cube $[-2,2]^3$ (the condition that the $c_k$ are pairwise distinct can be dropped, since $\bfw\mapsto\max_z\Vol_2(H_{\bfw,z}\cap S)$ is continuous: it is upper semicontinuous because limits of sections lie in sections, and lower semicontinuous because the area of a section through interior points of $S$ depends continuously on $(\bfw,z)$). More generally, for an arbitrary tetrahedron, $\sigma$ is the largest of the three numbers $\abs{\bfw\Cdot(\bfv_i+\bfv_j-\bfv_k-\bfv_l)}$, $\{i,j,k,l\}=\{0,1,2,3\}$, so that Theorem~\ref{thm:max3}, together with the same continuity argument, shows directly that the cross-section body of $S$ is the parallelepiped $\{\bfx\in\R^3:\abs{\bfx\Cdot(\bfv_i+\bfv_j-\bfv_k-\bfv_l)}\leqslant 3\Vol_3(S)\}$; Makai and Martini deduced that it is a parallelepiped from the regular case by affine invariance~\cite[Example~11.3 and Lemma~11.2]{MakMar98}.
\end{remark}

\section{Extremal sections of simplices}\label{sec:extremal}

The search for sections of extremal volume of classical convex bodies is a central topic in convex geometry; for the cube, the classical results are those of Hensley~\cite{Hen79} and Ball~\cite{Bal86}. For simplices the problems are harder, because the simplex is not centrally symmetric. We only sketch the main results and refer to the survey of Nayar and Tkocz~\cite{NayTko23} for a comprehensive account; for algorithms computing optimal sections of an arbitrary polytope in fixed dimension, see Brandenburg, De Loera, and Meroni~\cite{BraDeLMer25}. Here $\Delta_n$ denotes the regular $n$-simplex.

For an arbitrary $n$-simplex, the statement ``a hyperplane section of maximal volume is a facet'' is true for $n=3$ (Brands and Laman~\cite{BraLam63}, Eggleston~\cite{Egg63}) and false for $n=5$: Walkup~\cite{Wal68} constructed a $5$-simplex with a section larger than all its facets, and showed that the ratio of the largest section to the largest facet is unbounded as $n\to\infty$. Philip~\cite{Phi72} then proved that the statement holds for $n=4$ and fails for every $n\geqslant 5$. In every dimension, however, Eggleston, Gr\"unbaum, and Klee~\cite[Section~7]{EggGruKle64} showed that an $(n-1)$-dimensional polytope with at most $n+1$ vertices contained in an $n$-simplex has volume at most that of some facet; this covers, in particular, the sections by hyperplanes separating one vertex from the others.

For the regular simplex, almost all recent works start from the formula of Theorem~\ref{thm:mainDDSec}, written for $\Delta_n$ embedded in $\R^{n+1}$, or from its probabilistic counterpart in terms of weighted sums of independent exponential random variables (Section~\ref{sec:proba}). Webb~\cite{Web96} proved that the maximal central sections of $\Delta_n$ are those containing $n-1$ vertices (their volume is computed in Example~\ref{ex:Webb}); he also noted that results of Ball~\cite{Bal92} imply that the $k$-dimensional sections of $\Delta_n$ of maximal volume are its $k$-faces. Shorter proofs of Webb's theorem were given by Dirksen~\cite{Dir17} and by Brazitikos and Pandis~\cite{BraPan26}, and a dimension-free stability version by Myroshnychenko, Tang, Tatarko, and Tkocz~\cite{MyrTanTatTko25}. The conjecture that the minimal central sections are those parallel to a facet, which Filliman~\cite{Fil92} stated could be proved by his methods, without giving the details, resisted much longer. Brzezinski~\cite{Brz13} gave the first lower bound, Dirksen~\cite{Dir17} proved local minimality in all dimensions (his verification of global minimality for $n\leqslant 4$ relies on a proposition in which Ambrus and G\'argy\'an point out a gap), and Tang~\cite{Tan24} obtained a lower bound that is sharp up to a factor $1-o(1)$; a proof in all dimensions has recently been announced by Ambrus and G\'argy\'an~\cite{AmbGar26}. For hyperplanes at a fixed distance $t$ from the centroid, the sections containing $n-1$ vertices remain maximal for small $t$ (Dirksen~\cite{Dir17}; sharp range by Brazitikos and Pandis~\cite{BraPan26}), while for large $t$ the maximal sections are those parallel to a facet (K\"onig~\cite{Koe21,Koe25}, for $t$ above an explicit threshold when $n\geqslant 5$, and completely for $n=2,3$); the intermediate range is not fully settled.

We end with two questions suggested by Section~\ref{sec:sections}.
\begin{enumerate}
\item[(a)] Let $c_0<\cdots<c_n$ and $n\geqslant 3$. The maximizer $z^*$ of $\varphi$ is unique (Proposition~\ref{prop:maxgeneral}) and lies in $(c_1,c_{n-1})$, since, by \eqref{eq:secSum}, $\varphi$ is increasing on $[c_0,c_1]$ and decreasing on $[c_{n-1},c_n]$, with $\varphi'(c_1)>0>\varphi'(c_{n-1})$. Unlike in Theorem~\ref{thm:max3}, it need not lie in the middle knot interval: for $S=S'$ with $n=5$ and $\bfw=(1,2,3,5,11)$, so that $(c_0,\ldots,c_5)=(0,1,2,3,5,11)$, one finds $z^*\approx 3.027\in(c_3,c_4)$. Can the knot interval containing $z^*$ be determined in terms of the $c_k$?
\item[(b)] For which simplices is a hyperplane section of maximal volume a facet? By Philip's result~\cite{Phi72}, this holds for all simplices if and only if $n\leqslant 4$; for medial sections, Corollary~\ref{cor:medfacet} determines in which dimensions a medial section can exceed all facets. Which sections realize the maximum when it is not a facet?
\end{enumerate}

\section{Applications}\label{sec:applications}

\subsection{Linear combinations of uniform spacings and order statistics}\label{sec:proba}
Let $\boldsymbol{\lambda}=(\lambda_0,\ldots,\lambda_n)$ be uniformly distributed on the probability simplex $\{\boldsymbol{\lambda}\in[0,1]^{n+1}:\sum_i\lambda_i=1\}$ (whose projection onto the last $n$ coordinates is $S'$), that is, $\boldsymbol{\lambda}$ has the flat Dirichlet distribution $\mathrm{Dir}(1,\ldots,1)$. Equivalently, the point $\mathbf{X}=\sum_{k=0}^n\lambda_k\bfv_k$ is uniformly distributed on $S$. For real numbers $c_0,\ldots,c_n$, not all equal, the random variable $Y=\sum_{k=0}^nc_k\lambda_k$ has the same distribution as $\bfw\Cdot\mathbf{X}$ whenever $\bfw\Cdot\bfv_k=c_k$ for all $k$. Hence Theorems~\ref{thm:mainmain} and \ref{thm:mainDDSec} give the distribution function and the density of $Y$:
$$
\Pr[Y\leqslant z] ~=~ \dd{({\,\Cdot\,}-z)_{-}^n}{c_0,\ldots,c_n}\, ,\qquad
f_Y(z) ~=~ n\,\dd{({\,\Cdot\,}-z)_{+}^{n-1}}{c_0,\ldots,c_n}\, .
$$

This has a classical interpretation in terms of order statistics. Let $U_{1:n}\leqslant\cdots\leqslant U_{n:n}$ be the order statistics of a sample of $n$ independent random variables uniformly distributed on $[0,1]$, and set $U_{0:n}=0$ and $U_{n+1:n}=1$. The spacings $\lambda_k=U_{k+1:n}-U_{k:n}$ $(k=0,\ldots,n)$ are uniformly distributed on the probability simplex (see, e.g., \cite{DavNag03}). Any linear combination $L=\sum_{i=1}^na_iU_{i:n}$ can be written as $L=\sum_{k=0}^nc_k\lambda_k$ with $c_k=\sum_{i=k+1}^na_i$, so that the distribution function of $L$ is given by the formula above. Their densities were obtained by Kabe~\cite{Kab70}, from the Hermite--Genocchi formula, and their distributions by Weisberg~\cite{Wei71}, who extended the work of Dempster and Kleyle~\cite{DemKle68} and gave a recursive algorithm; in particular, the distribution function of $L$ is a spline of degree $n$ with knots at the $c_k$. More generally, Marichal and Kojadinovic~\cite{MarKoj08} obtained, in terms of divided differences and B-splines, the distribution functions and the moments of linear combinations of lattice polynomials of independent uniform random variables (Lov\'asz extensions, which include discrete Choquet integrals), i.e., the continuous functions on $[0,1]^n$ that are linear on each simplex of the standard triangulation of the cube. Kojadinovic and Marichal~\cite{KojMar09} extended these results to other continuous distributions, notably the exponential one, and gave an explicit $O(n^2)$ algorithm for the uniform case. For instance, for a uniform sample, the sample L-moments of Hosking~\cite{Hos90}, which are linear combinations of order statistics and whose exact sampling distributions are difficult to obtain in general, have distribution functions given by this formula. Joint distributions of several such linear combinations, which correspond to intersections of a simplex with several halfspaces, were studied in \cite{DemKle68,AliMea69,Huf88}.

Similarly, if $E_0,\ldots,E_n$ are independent standard exponential random variables and $T=\sum_kE_k$ (a gamma variable with shape $n+1$), then $(E_0/T,\ldots,E_n/T)$ is uniformly distributed on the probability simplex and independent of $T$; as observed by Dempster and Kleyle~\cite{DemKle68}, this representation yields a short derivation of the distribution of $Y$. Consequently, since $W_z=\sum_k(c_k-z)E_k=T(Y-z)$ and $\mathbb{E}[1/T]=1/n$, we have $f_Y(z)=n\,f_{W_z}(0)$: sections of simplices are, up to the factor $n$, values at the origin of densities of weighted sums of independent exponential random variables, the point of view adopted in most recent works on extremal sections (Section~\ref{sec:extremal}). The aggregation property of the Dirichlet distribution (sums of coordinates over disjoint blocks are again Dirichlet distributed) is the probabilistic form of the argument used in the proof of Proposition~\ref{prop:MedSect}.

The same distribution appears in finance: if long-only portfolios are taken to be uniformly distributed on the simplex of weights, the return of a random portfolio is the variable $Y$ above, with $c_0,\ldots,c_n$ the asset returns~\cite{CalChaEmiFis18,CalChaEmi21}. Cal\`es, Chalkis, and Emiris~\cite{CalChaEmi21} note that the explicit sum formula is numerically unstable for about twenty assets or more, and that coinciding returns require care; both issues are handled by the divided difference form and the recurrences of Section~\ref{sec:Bsplines}. The same law is that of a diagonal entry of a uniformly distributed matrix in the unitary orbit of a Hermitian matrix with eigenvalues $c_0,\ldots,c_n$~\cite[Section~8]{OlsVer96}, known in quantum information as its ``numerical shadow''~\cite{DunGawHolPucZyc11}.

\subsection{B-splines and numerical analysis}\label{sec:Bsplines}
Let $t_0\leqslant\cdots\leqslant t_n$ be real numbers with $t_0<t_n$. The B-spline of degree $n-1$ (with the normalization of Curry and Schoenberg) with knots $t_0,\ldots,t_n$ is the function
$$
M(z\mid t_0,\ldots,t_n) ~=~ n\,\dd{({\,\Cdot\,}-z)_{+}^{n-1}}{t_0,\ldots,t_n}\qquad (z\in\R),
$$
which is nonnegative, supported on $[t_0,t_n]$, and has integral $1$. Curry and Schoenberg~\cite{CurSch66} showed that $M(\cdot\mid t_0,\ldots,t_n)$ is the density of the image of the uniform distribution on an $n$-simplex under an affine map taking the values $t_0,\ldots,t_n$ at the vertices; that is, in our notation and assuming $\|\bfw\|_2=1$,
$$
\Vol_{n-1}(H_{\bfw,z}\cap S) ~=~ \Vol_n(S)\, M(z\mid c_0,\ldots,c_n)\, .
$$
This is exactly the content of Theorem~\ref{thm:mainDDSec}, while Theorem~\ref{thm:mainmain} states that the relative volume of a slice is the integral $\int_{-\infty}^zM(t\mid c_0,\ldots,c_n)\,dt$ of a B-spline. Thus the whole machinery of B-splines applies to slices and sections of simplices. In particular:
\begin{enumerate}
\item[(i)] the de Boor--Cox recurrence for B-splines~\cite{deB72,Cox72}, found independently by Varsi~\cite{Var73} in the geometric setting (see also \cite{Ali73,MarKoj08}), provides a numerically stable algorithm, using $O(n^2)$ arithmetic operations, for computing the volumes $\Vol_{n-1}(H_{\bfw,z}\cap S)$ and, with the integration formula for B-splines, $\Vol_n(G_{\bfw,z}\cap S)$, even when some of the values $c_k$ coincide or are close to each other (compare Remark~\ref{rem:nterms}(b));
\item[(ii)] the parallel section function $\varphi$ of Section~\ref{sec:max} is a piecewise polynomial of degree at most $n-1$ in $z$, of class $C^{n-1-m}$ at a knot of multiplicity $m$; moreover, it is unimodal (``bell-shaped''; see Proposition~\ref{prop:maxgeneral}), a fact already noticed in \cite{CurSch66}.
\end{enumerate}
More generally, the sections of an $n$-simplex by the affine subspaces of codimension $d$ parallel to a fixed one define the \emph{multivariate B-splines} or \emph{simplex splines} on $\R^d$ (de Boor~\cite{deB76}, Micchelli~\cite{Mic80}, Dahmen~\cite{Dah80}); parallelepipeds give the box splines of de Boor and H\"ollig~\cite{deBHol83} (see also \cite{KarMicRin86,DahMic86}). Since every $d$-polytope with $f$ facets is affinely equivalent to the intersection of an $(f-1)$-simplex with a $d$-dimensional affine subspace (Perles; see \cite[Section~5.1]{Gru03}), the volume of any polytope is, up to a normalizing factor, a value of a multivariate B-spline.

\section*{Appendix: Proofs}

\begin{proof}[Proof of Proposition~\ref{prop:CharNSimplex}]
The set defined by \eqref{eq:defhyp} is an $n$-simplex if and only if, for every $i$, the $n$ hyperplanes $a_{l0}+\sum_ja_{lj}x_j=0$ ($l\neq i$) meet in a single point $\bfv_i$ satisfying the $i$th inequality strictly. By the cofactor expansion $\sum_{j=0}^na_{lj}A^{\circ}_{ij}=\delta_{li}\det A^{\circ}$, the vector $(A^{\circ}_{i0},\ldots,A^{\circ}_{in})$ is orthogonal to the rows $l\neq i$ of $A^{\circ}$, so that this point exists and is unique if and only if $A^{\circ}_{i0}\neq 0$, and then $v_{ij}=A^{\circ}_{ij}/A^{\circ}_{i0}$ (Cramer's rule). The same expansion gives $a_{i0}+\sum_ja_{ij}v_{ij}=\det(A^{\circ})/A^{\circ}_{i0}$, which is negative if and only if $\det(A^{\circ})A^{\circ}_{i0}<0$. Finally, up to the order of its rows, the $i$th column of $V$ is the $i$th row $(A^{\circ}_{i0},\ldots,A^{\circ}_{in})$ of the cofactor matrix of $A^{\circ}$ divided by $A^{\circ}_{i0}$; since the cofactor matrix has determinant $(\det A^{\circ})^n$, the volume formula follows from \eqref{eq:volS}.
\end{proof}

\begin{proof}[Proof of Lemma~\ref{claim:trS}]
The affine map $T_p^{-1}\colon\bfx'\mapsto\bfv_p+B_p\bfx'$ sends $\mathbf{0}$ to $\bfv_p$ and the unit vectors $\mathbf{e}_1,\ldots,\mathbf{e}_n$ to the other vertices of $S$ ($\mathbf{e}_j\mapsto\bfv_{j-1}$ if $j\leqslant p$, and $\mathbf{e}_j\mapsto\bfv_j$ if $j>p$). Since $S$ is an $n$-simplex, $B_p$ is invertible, and $T_p$ maps $S=\mathrm{conv}\{\bfv_0,\ldots,\bfv_n\}$ onto $\mathrm{conv}\{\mathbf{0},\mathbf{e}_1,\ldots,\mathbf{e}_n\}=S'$ and multiplies volumes by the constant $\Vol_n(S')/\Vol_n(S)$. Moreover, $\bfw\Cdot\bfx=\bfw\Cdot\bfv_p+(B_p^T\bfw)\Cdot\bfx'$, so that $T_p(G_{\bfw,z})=G_{\bfw',z'}$, and the components of $\bfw'=B_p^T\bfw$ are the numbers $\bfw\Cdot(\bfv_k-\bfv_p)=c_k-c_p$ ($k\neq p$), which are nonnegative if $p=p^*$.
\end{proof}

\begin{proof}[Proof of Lemma~\ref{claim:VolSk}]
Set $\mathbf{e}_0=\mathbf{0}$ and recall that $0=w'_0<w'_1<\cdots<w'_n$. Every $\bfx\in S^k$ satisfies
$$
\bfw'\Cdot\bfx ~=~ w'_k\,(\mathbf{1}\Cdot\bfx)+\sum_{i\neq k}(w'_i-w'_k)\,x_i ~\geqslant~ w'_k\, ,
$$
where $i$ ranges over $\{1,\ldots,n\}\setminus\{k\}$: each term of the sum is nonnegative by the sign conditions on the $x_i$, and $w'_k(\mathbf{1}\Cdot\bfx)\geqslant w'_k$ (trivially if $k=0$, and because $\mathbf{1}\Cdot\bfx\geqslant 1$ and $w'_k>0$ if $k\geqslant 1$). Hence, if $z'\leqslant w'_k$, then $S^k\subseteq H_{\bfw',z'}$ and $\Vol_n(S^k)=0$.

Assume now that $z'>w'_k$, and set $a_j=(z'-w'_k)/(w'_j-w'_k)$ for $j\neq k$. The $n+1$ hyperplanes bounding $S^k$ meet $n$ at a time in the $n+1$ points
$$
\mathbf{e}_k\qquad\text{and}\qquad \mathbf{e}_k+a_j(\mathbf{e}_j-\mathbf{e}_k)\qquad (j\neq k).
$$
Indeed, $\mathbf{e}_k$ satisfies with equality all the defining inequalities except $\bfw'\Cdot\bfx\leqslant z'$, and $\mathbf{e}_k+a_j(\mathbf{e}_j-\mathbf{e}_k)$ is the point of $H_{\bfw',z'}$ that satisfies with equality all of them except the sign condition on $x_j$ if $j\geqslant 1$, and except $\mathbf{1}\Cdot\bfx\geqslant 1$ if $j=0$. Moreover, each of these points satisfies the remaining inequality strictly: $\bfw'\Cdot\mathbf{e}_k=w'_k<z'$; $a_j<0$ if $j<k$ and $a_j>0$ if $j>k$; and, for $j=0$, $\mathbf{1}\Cdot(1-a_0)\mathbf{e}_k=z'/w'_k>1$. Since the vectors $\mathbf{e}_j-\mathbf{e}_k$ ($j\neq k$) are linearly independent, these $n+1$ points are affinely independent, and each of the $n+1$ bounding hyperplanes contains exactly $n$ of them; the halfspaces defining $S^k$ are then exactly the facet halfspaces of their convex hull, and a simplex is the intersection of its facet halfspaces, so this convex hull is $S^k$. As $\abs{\det[\mathbf{e}_j-\mathbf{e}_k]_{j\neq k}}=1$, we obtain
\[
\Vol_n(S^k) ~=~ \frac{1}{n!}\prod_{j\neq k}\abs{a_j} ~=~ \frac{(z'-w'_k)^n}{n!\,\prod_{i\neq k}\abs{w'_i-w'_k}}\, .\qedhere
\]
\end{proof}

\begin{proof}[Proof of Lemma~\ref{claim:AltSum}]
Set $S^{n+1}=S^{n+2}=\varnothing$ and $D_k=S^k\setminus S^{k+1}$ for $k=0,\ldots,n+1$. Comparing the defining inequalities, one checks that $D_0=S^0\cap\{\mathbf{1}\Cdot\bfx<1\}$, which differs from $G_{\bfw',z'}\cap S'$ by a null set, that $D_{k}=S^{k}\cap\{x_{k}>0\}$ for $k=1,\ldots,n$ (for $k=n$, $D_n=S^n$ and $x_n\geqslant 1$ on $S^n$), and that
$$
S^k\cap S^{k+1} ~=~ S^{k+1}\cap\{x_{k+1}\geqslant 0\}\qquad (k=0,\ldots,n-1).
$$
Hence $S^k\cap S^{k+1}$ and $D_{k+1}$ differ by a set of measure zero for $k=0,\ldots,n$, and since every $S^k$ is a simplex or a null set (Lemma~\ref{claim:VolSk}), so that all these volumes are finite,
$$
\Vol_n(S^k) ~=~ \Vol_n(D_k)+\Vol_n(D_{k+1})\qquad (k=0,\ldots,n).
$$
As $D_{n+1}=\varnothing$, telescoping gives $\Vol_n(D_0)=\sum_{k=0}^n(-1)^k\Vol_n(S^k)$, which is the lemma.
\end{proof}

\begin{proof}[Proof of \eqref{eq:mainmain2} (combinatorial proof)]
We first prove \eqref{eq:main} under the assumptions $0=w'_0<w'_1<\cdots<w'_n$. By Lemmas~\ref{claim:VolSk} and \ref{claim:AltSum},
$$
\Vol_n(G_{\bfw',z'}\cap S') ~=~ \sum_{k=0}^n (-1)^k\,\frac{(z'-w'_k)_+^n}{n!\,\prod_{i\neq k}\abs{w'_i-w'_k}}\, .
$$
Exactly $n-k$ of the factors $w'_k-w'_i$ ($i\neq k$) are negative, namely those with $i>k$. Hence $(-1)^k\prod_{i\neq k}\abs{w'_i-w'_k}^{-1}=(-1)^n\prod_{i\neq k}(w'_k-w'_i)^{-1}$, and since $(-1)^n(z'-w'_k)_+^n=(w'_k-z')_-^n$, we obtain \eqref{eq:main}.

Now let $S$, $\bfw$, and $z$ be as in the statement, and apply Lemma~\ref{claim:trS} with $p=p^*$ (which is unique since the $c_k$ are distinct). After a permutation of the coordinates, which does not affect the volume of the slice of $S'$, the numbers $w'_0=0,w'_1,\ldots,w'_n$ are the numbers $c_k-c_{p^*}$ $(k=0,\ldots,n)$ arranged in increasing order, and $z'=z-c_{p^*}$. In \eqref{eq:main}, each term corresponds to an index $k$ and involves only the differences $w'_k-z'=c_k-z$ and $w'_k-w'_i=c_k-c_i$. Since $\Vol_n(S')=1/n!$, Lemma~\ref{claim:trS} gives the first equality in \eqref{eq:mainmain2}. The second one follows from $(c_k-z)_-^n=0$ if $c_k\geqslant z$.
\end{proof}

\begin{proof}[Proof of Theorem~\ref{thm:mainDDSec}]
Let $\varphi(t)=\Vol_{n-1}(H_{\bfw,t}\cap S)$. By Fubini's theorem in an orthonormal coordinate system whose first axis is directed by $\bfw$, we have $\Vol_n(G_{\bfw,z}\cap S)=\|\bfw\|_2^{-1}\int_{-\infty}^{z}\varphi(t)\,dt$ (see also \cite{Las83}). The function $\varphi$ vanishes outside $[c_{\min},c_{\max}]$ and is continuous on $(c_{\min},c_{\max})$: for $n=1$ it equals $1$ there, and for $n\geqslant 2$, $\varphi^{1/(n-1)}$ is concave there (Brunn's principle, which follows from the Brunn--Minkowski inequality alone, as in the first paragraph of the proof of Proposition~\ref{prop:maxgeneral}, independently of the present theorem). Hence $\varphi(z)=\|\bfw\|_2\,\partial_z\Vol_n(G_{\bfw,z}\cap S)$ for $z\notin\{c_0,\ldots,c_n\}$. For such $z$, the function $(t,y)\mapsto(t-y)_-^n$ is smooth near each $(c_k,z)$, and a divided difference with (possibly repeated) nodes is a fixed linear combination of values and derivatives at the nodes; we may therefore differentiate \eqref{eq:mainDD2} under the divided difference, which gives the first equality in \eqref{eq:secDD}. The second one follows because $(t-z)^{n-1}=(t-z)_+^{n-1}+(t-z)_-^{n-1}$ has degree $n-1$ in $t$, so that its $n$th divided difference vanishes; \eqref{eq:secSum} then follows from \eqref{eq:dvddp}. Finally, if $n\geqslant 2$ and the $c_k$ are distinct, both sides of \eqref{eq:secSum} are continuous on $\R$ (a term $(c_k-z)^{n-1}$ appears or disappears only where it vanishes, and $\varphi(z)\to0$ as $z$ tends to $c_{\min}$ or $c_{\max}$, where the section shrinks to a vertex), so the identity holds for all $z$.
\end{proof}

\begin{proof}[Derivation of \eqref{eq:medial1} from Theorem~\ref{thm:mainDDSec}]
With the notation of the proof of Proposition~\ref{prop:MedSect}, we may assume $c_0<z$. Set $b=\|\bfw\|_2D>0$, so that $c_k-z=-b$ for $k<r$ and $c_k-z=b$ for $k\geqslant r$. By \eqref{eq:secDD} and \eqref{eq:DDtranslation},
$$
\frac{\Vol_{n-1}(H\cap S)}{\Vol_n(S)} ~=~ -n\|\bfw\|_2\,\dd{g}{\underbrace{-b,\ldots,-b}_{r},\underbrace{b,\ldots,b}_{s}}\, ,\qquad g(t)=t_-^{n-1}.
$$
Since $g$ vanishes on $[0,\infty)$, we have, by the observation following \eqref{eq:dvddp}, $\dd{g}{t,b,\ldots,b}=t^{n-1}(t-b)^{-s}$ for $t<0$ (see also Horwitz~\cite[Lemma~1]{Hor95}), so that, by \eqref{eq:ddlimproc2},
$$
\dd{g}{\underbrace{-b,\ldots,-b}_{r},\underbrace{b,\ldots,b}_{s}} ~=~ \frac{1}{(r-1)!}\,\frac{d^{r-1}}{dt^{r-1}}\Big[t^{n-1}(t-b)^{-s}\Big]_{t=-b} ~=~ -\frac{1}{2^nb}\binom{n-1}{r-1}\, ,
$$
where the last equality follows from the Leibniz rule and elementary binomial identities. Since $n\binom{n-1}{r-1}=r\binom{n}{r}$ and $\|\bfw\|_2/b=1/D$, we obtain \eqref{eq:medial1}.
\end{proof}

\begin{proof}[Proof of Proposition~\ref{prop:maxgeneral}]
For $c_{\min}\leqslant z_1<z_2\leqslant c_{\max}$ and $\theta\in[0,1]$, convexity of $S$ gives $H_{\bfw,(1-\theta)z_1+\theta z_2}\cap S\supseteq(1-\theta)(H_{\bfw,z_1}\cap S)+\theta(H_{\bfw,z_2}\cap S)$, and the Brunn--Minkowski inequality in dimension $n-1$ shows that $\varphi^{1/(n-1)}$ is concave on $[c_{\min},c_{\max}]$. Since $\varphi$ is upper semicontinuous (Hausdorff limits of sections $H_{\bfw,z_k}\cap S$ with $z_k\to z$ lie in $H_{\bfw,z}\cap S$) and $\varphi^{1/(n-1)}$ is concave (a concave function on a closed interval is lower semicontinuous), $\varphi$ is continuous on $[c_{\min},c_{\max}]$, its maximum is attained, and the set of maximizers, a superlevel set of a concave function, is a closed interval $[\alpha,\beta]$.

Suppose that $\alpha<\beta$, and set $Q_z=H_{\bfw,z}\cap S$. Since $\varphi^{1/(n-1)}$ is constant on $[\alpha,\beta]$, for $z=(1-\theta)\alpha+\theta\beta$ we have equality in the Brunn--Minkowski inequality for $Q_\alpha$ and $Q_\beta$, and $Q_z\supseteq(1-\theta)Q_\alpha+\theta Q_\beta$ with equal volumes. Hence $Q_\alpha$ and $Q_\beta$ are homothetic, thus translates, $Q_\beta=Q_\alpha+\boldsymbol{\tau}$, and $Q_z=Q_\alpha+\theta\boldsymbol{\tau}$, so that $S\cap\{\alpha\leqslant\bfw\Cdot\bfx\leqslant\beta\}$ is the prism $\mathrm{conv}(Q_\alpha\cup Q_\beta)$, whose edges joining the two bases are parallel to $\boldsymbol{\tau}$. Its extreme points lie in $Q_\alpha\cup Q_\beta$, so no vertex of $S$ satisfies $\alpha<c_k<\beta$. As $S$ has $n+1\geqslant 3$ vertices, there is a vertex $\bfv$ in one of the closed halfspaces $\{\bfw\Cdot\bfx\leqslant\alpha\}$, $\{\bfw\Cdot\bfx\geqslant\beta\}$ and two vertices $\bfv',\bfv''$ in the other. Since every face of $S$ meets the slab in a face of the prism, the edges $[\bfv,\bfv']$ and $[\bfv,\bfv'']$ of $S$ meet the slab in two edges of the prism joining its bases, which are not parallel, a contradiction. Hence $\alpha=\beta$.

If $n\geqslant 3$ and the $c_k$ are distinct, then, by \eqref{eq:secSum}, crossing a node $c_k$ changes $\varphi$ by a multiple of $(c_k-z)^{n-1}$, which vanishes there with its first $n-2$ derivatives; hence $\varphi\in C^{n-2}(\R)\subseteq C^1(\R)$. As $\varphi(c_{\min})=\varphi(c_{\max})=0<\max\varphi$, the maximizer is an interior critical point, and differentiating \eqref{eq:secDD} (off the nodes, and then at the nodes by continuity) gives $\varphi'(z)=n(n-1)\|\bfw\|_2\Vol_n(S)\,\dd{({\,\Cdot\,}-z)_{-}^{n-2}}{c_0,\ldots,c_n}$. Conversely, at a zero $z_0\in(c_{\min},c_{\max})$ of $\varphi'$, the positive concave differentiable function $\varphi^{1/(n-1)}$ attains its maximum, so $z_0=z^*$.
\end{proof}

\section*{Declaration of generative AI and AI-assisted technologies in the manuscript preparation process}
The following results and proof ideas are due to the author: the signed decomposition of Section~\ref{sec:combproof} and the combinatorial proof based on it (which completes the argument sketched in \cite{DemKle68}), Proposition~\ref{prop:MedSect} (formulas \eqref{eq:medial1} and \eqref{eq:medial2}, and the description of the medial hyperplane) and its derivation from Theorem~\ref{thm:mainDDSec}, and Theorem~\ref{thm:max3}. During the preparation of this work the author used Claude (Anthropic) to assist with the literature search, the drafting of Sections~\ref{sec:extremal} and \ref{sec:applications}, the detailed write-up of several proofs, and the numerical and symbolic verification of the formulas. The following were found with the assistance of this tool, starting from the author's formula \eqref{eq:medial1}, and were checked by the author: the results of Remark~\ref{rem:medialgen}, of Corollaries~\ref{cor:vecmed} and \ref{cor:medfacet} and of the comments following them, the uniqueness statement in Proposition~\ref{prop:maxgeneral}, the description of the cross-section body of an arbitrary tetrahedron in Remark~\ref{rem:cube}, and the example in Section~\ref{sec:extremal}(a); and the present versions of the proofs of Lemmas~\ref{claim:trS} and \ref{claim:VolSk}, of Proposition~\ref{prop:MedSect} (by Cavalieri's principle), and of Theorem~\ref{thm:max3}. After using this tool, the author reviewed and edited the content as needed and takes full responsibility for the content of the publication.


\begin{thebibliography}{99}

\bibitem{Ali69}
M.~M. Ali.
\newblock Distribution of linear combination of order statistics from the rectangular population.
\newblock {\em Bull. Inst. Statist. Res. Tr.}, 3:1--21, 1969.

\bibitem{Ali70}
M.~M. Ali.
\newblock On some extremal simplexes.
\newblock {\em Pacific J. Math.}, 33:1--14, 1970.

\bibitem{Ali73}
M.~M. Ali.
\newblock Content of the frustum of a simplex.
\newblock {\em Pacific J. Math.}, 48:313--322, 1973.

\bibitem{AliMea69}
M.~M. Ali and E.~R. Mead.
\newblock On the distribution of several linear combinations of order statistics from the uniform distribution.
\newblock {\em Bull. Inst. Statist. Res. Tr.}, 3:22--41, 1969.

\bibitem{AmbGar26}
G.~Ambrus and B.~G\'argy\'an.
\newblock Minimal central slices of the regular simplex.
\newblock Preprint, arXiv:2609.12714, 2026.

\bibitem{BalBerDeLKopVer11}
V.~Baldoni, N.~Berline, J.~A. De~Loera, M.~K\"oppe, and M.~Vergne.
\newblock How to integrate a polynomial over a simplex.
\newblock {\em Math. Comp.}, 80(273):297--325, 2011.

\bibitem{Bal86}
K.~Ball.
\newblock Cube slicing in $\mathbf{R}^n$.
\newblock {\em Proc. Amer. Math. Soc.}, 97(3):465--473, 1986.

\bibitem{Bal92}
K.~Ball.
\newblock Ellipsoids of maximal volume in convex bodies.
\newblock {\em Geom. Dedicata}, 41(2):241--250, 1992.

\bibitem{BarSmi79}
D.~L. Barrow and P.~W. Smith.
\newblock Spline notation applied to a volume problem.
\newblock {\em Amer. Math. Monthly}, 86(1):50--51, 1979.

\bibitem{Blu70}
L.~M. Blumenthal.
\newblock {\em Theory and applications of distance geometry}. 2nd ed.
\newblock Chelsea, New York, 1970.

\bibitem{BraDeLMer25}
M.-C. Brandenburg, J.~A. De~Loera, and C.~Meroni.
\newblock The best ways to slice a polytope.
\newblock {\em Math. Comp.}, 94(352):1003--1042, 2025.

\bibitem{BraLam63}
J.~J. A.~M. Brands and G.~Laman.
\newblock Plane section of a tetrahedron.
\newblock {\em Amer. Math. Monthly}, 70:338--339, 1963.

\bibitem{BraPan26}
S.~Brazitikos and C.~Pandis.
\newblock Restricted hyperplane sections of the cross-polytope and the simplex.
\newblock {\em J. Lond. Math. Soc. (2)}, 114(4):Paper No.~e70753, 2026.

\bibitem{Brz13}
P.~Brzezinski.
\newblock Volume estimates for sections of certain convex bodies.
\newblock {\em Math. Nachr.}, 286(17-18):1726--1743, 2013.

\bibitem{CalChaEmi21}
L.~Cal\`es, A.~Chalkis, and I.~Z. Emiris.
\newblock The cross-sectional distribution of portfolio returns and applications.
\newblock Preprint, arXiv:2105.06573, 2021.

\bibitem{CalChaEmiFis18}
L.~Cal\`es, A.~Chalkis, I.~Z. Emiris, and V.~Fisikopoulos.
\newblock Practical volume computation of structured convex bodies, and an application to modeling portfolio dependencies and financial crises.
\newblock In {\em 34th International Symposium on Computational Geometry (SoCG 2018)}, volume~99 of {\em LIPIcs}, pages 19:1--19:15, 2018.

\bibitem{ChoCho01}
Y.~Cho and E.~Cho.
\newblock The volume of simplices clipped by a half space.
\newblock {\em Appl. Math. Lett.}, 14(6):731--735, 2001.

\bibitem{Cox72}
M.~G. Cox.
\newblock The numerical evaluation of {B}-splines.
\newblock {\em J. Inst. Math. Appl.}, 10:134--149, 1972.

\bibitem{CraYet20}
L.~Crane and D.~N. Yetter.
\newblock Tetrahedral geometry from areas.
\newblock {\em Amer. Math. Monthly}, 127(8):726--733, 2020.

\bibitem{CurSch66}
H.~B. Curry and I.~J. Schoenberg.
\newblock On P\'olya frequency functions {IV}: {T}he fundamental spline functions and their limits.
\newblock {\em J. Analyse Math.}, 17:71--107, 1966.

\bibitem{Dah80}
W.~Dahmen.
\newblock On multivariate {B}-splines.
\newblock {\em SIAM J. Numer. Anal.}, 17(2):179--191, 1980.

\bibitem{DahMic86}
W.~Dahmen and C.~A. Micchelli.
\newblock Statistical encounters with {B}-splines.
\newblock In J.~S. Marron, editor, {\em Function Estimates (Arcata, 1985)}, volume~59 of {\em Contemp. Math.}, pages 17--48. Amer. Math. Soc., Providence, RI, 1986.

\bibitem{DavNag03}
H.~A. David and H.~N. Nagaraja.
\newblock {\em Order statistics}. 3rd ed.
\newblock Wiley Series in Probability and Statistics. John Wiley \& Sons, Hoboken, NJ, 2003.

\bibitem{Dav75}
P.~J. Davis.
\newblock {\em Interpolation and approximation}.
\newblock Dover Publications, New York, 1975.

\bibitem{deB72}
C.~de~Boor.
\newblock On calculating with {B}-splines.
\newblock {\em J. Approx. Theory}, 6:50--62, 1972.

\bibitem{deB76}
C.~de~Boor.
\newblock Splines as linear combinations of {B}-splines. {A} survey.
\newblock In {\em Approximation Theory II}, pages 1--47. Academic Press, New York, 1976.

\bibitem{deB05}
C.~de~Boor.
\newblock Divided differences.
\newblock {\em Surv. Approx. Theory}, 1:46--69, 2005.

\bibitem{deBHol83}
C.~de~Boor and K.~H\"ollig.
\newblock {B}-splines from parallelepipeds.
\newblock {\em J. Analyse Math.}, 42:99--115, 1982/83.

\bibitem{DemKle68}
A.~P. Dempster and R.~M. Kleyle.
\newblock Distributions determined by cutting a simplex with hyperplanes.
\newblock {\em Ann. Math. Statist.}, 39(5):1473--1478, 1968.

\bibitem{DeVLor93}
R.~A. DeVore and G.~G. Lorentz.
\newblock {\em Constructive approximation}.
\newblock Springer-Verlag, Berlin, 1993.

\bibitem{Dir17}
H.~Dirksen.
\newblock Sections of the regular simplex -- volume formulas and estimates.
\newblock {\em Math. Nachr.}, 290(16):2567--2584, 2017.

\bibitem{DunGawHolPucZyc11}
C.~F. Dunkl, P.~Gawron, J.~A. Holbrook, Z.~Pucha{\l}a, and K.~\.Zyczkowski.
\newblock Numerical shadows: measures and densities on the numerical range.
\newblock {\em Linear Algebra Appl.}, 434(9):2042--2080, 2011.

\bibitem{Egg63}
H.~G. Eggleston.
\newblock Plane section of a tetrahedron.
\newblock {\em Amer. Math. Monthly}, 70:1108, 1963.

\bibitem{EggGruKle64}
H.~G. Eggleston, B.~Gr\"unbaum, and V.~Klee.
\newblock Some semicontinuity theorems for convex polytopes and cell-complexes.
\newblock {\em Comment. Math. Helv.}, 39:165--188, 1964.

\bibitem{Far08}
M.~Farber.
\newblock Topology of random linkages.
\newblock {\em Algebr. Geom. Topol.}, 8(1):155--171, 2008.

\bibitem{Fil92}
P.~Filliman.
\newblock The volume of duals and sections of polytopes.
\newblock {\em Mathematika}, 39(1):67--80, 1992.

\bibitem{Ger81}
L.~Gerber.
\newblock The volume cut off a simplex by a half-space.
\newblock {\em Pacific J. Math.}, 94:311--314, 1981.

\bibitem{Gru03}
B.~Gr\"unbaum.
\newblock {\em Convex polytopes}. 2nd ed.
\newblock Volume 221 of {\em Graduate Texts in Mathematics}. Springer-Verlag, New York, 2003.

\bibitem{Hav24}
T.~F. Havel.
\newblock Heron's formula in higher dimensions.
\newblock {\em Adv. Appl. Clifford Algebras}, 34:Paper No.~9, 2024.

\bibitem{Hen79}
D.~Hensley.
\newblock Slicing the cube in $\mathbf{R}^n$ and probability (bounds for the measure of a central cube slice in $\mathbf{R}^n$ by probability methods).
\newblock {\em Proc. Amer. Math. Soc.}, 73(1):95--100, 1979.

\bibitem{Hor95}
A.~Horwitz.
\newblock Means and divided differences.
\newblock {\em J. Math. Anal. Appl.}, 191(3):618--632, 1995.

\bibitem{Hos90}
J.~R.~M. Hosking.
\newblock L-moments: analysis and estimation of distributions using linear combinations of order statistics.
\newblock {\em J. Roy. Statist. Soc. Ser. B}, 52(1):105--124, 1990.

\bibitem{Huf88}
F.~Huffer.
\newblock Divided differences and the joint distribution of linear combinations of spacings.
\newblock {\em J. Appl. Probab.}, 25(2):346--354, 1988.

\bibitem{Kab70}
D.~G. Kabe.
\newblock On a multiple integral useful in order statistics distribution theory.
\newblock {\em Canad. Math. Bull.}, 13(3):311--315, 1970.

\bibitem{KarMicRin86}
S.~Karlin, C.~A. Micchelli, and Y.~Rinott.
\newblock Multivariate splines: a probabilistic perspective.
\newblock {\em J. Multivariate Anal.}, 20(1):69--90, 1986.

\bibitem{KleSudWat89}
F.~C. Klebaner, A.~Sudbury, and G.~A. Watterson.
\newblock The volumes of simplices, or, find the penguin.
\newblock {\em J. Austral. Math. Soc. Ser. A}, 47(2):263--268, 1989.

\bibitem{Koe21}
H.~K\"onig.
\newblock Non-central sections of the simplex, the cross-polytope and the cube.
\newblock {\em Adv. Math.}, 376:107458, 2021.

\bibitem{Koe25}
H.~K\"onig.
\newblock Non-central sections of the regular $n$-simplex.
\newblock {\em Pure Appl. Funct. Anal.}, 10(5):1287--1321, 2025.

\bibitem{KojMar09}
I.~Kojadinovic and J.-L. Marichal.
\newblock On the moments and distribution of discrete {C}hoquet integrals from continuous distributions.
\newblock {\em J. Comput. Appl. Math.}, 230(1):83--94, 2009.

\bibitem{Las83}
J.~B. Lasserre.
\newblock An analytical expression and an algorithm for the volume of a convex polyhedron in $\mathbf{R}^n$.
\newblock {\em J. Optim. Theory Appl.}, 39(3):363--377, 1983.

\bibitem{Las15}
J.~B. Lasserre.
\newblock Volume of slices and sections of the simplex in closed form.
\newblock {\em Optim. Lett.}, 9(7):1263--1269, 2015.

\bibitem{LasAvr01}
J.~B. Lasserre and K.~E. Avrachenkov.
\newblock The multi-dimensional version of $\int_a^b x^p\,dx$.
\newblock {\em Amer. Math. Monthly}, 108(2):151--154, 2001.

\bibitem{Law91}
J.~Lawrence.
\newblock Polytope volume computation.
\newblock {\em Math. Comp.}, 57(195):259--271, 1991.

\bibitem{MakMar96}
E.~Makai, Jr. and H.~Martini.
\newblock The cross-section body, plane sections of convex bodies and approximation of convex bodies. {I}.
\newblock {\em Geom. Dedicata}, 63(3):267--296, 1996.

\bibitem{MakMar98}
E.~Makai, Jr. and H.~Martini.
\newblock The cross-section body, plane sections of convex bodies and approximation of convex bodies. {II}.
\newblock {\em Geom. Dedicata}, 70(3):283--303, 1998.

\bibitem{MarKoj08}
J.-L. Marichal and I.~Kojadinovic.
\newblock Distribution functions of linear combinations of lattice polynomials from the uniform distribution.
\newblock {\em Statist. Probab. Lett.}, 78(8):985--991, 2008.

\bibitem{MarMos08}
J.-L. Marichal and M.~J. Mossinghoff.
\newblock Slices, slabs, and sections of the unit hypercube.
\newblock {\em Online J. Anal. Comb.}, 3:Art.~1, 2008.

\bibitem{Mar89}
H.~Martini.
\newblock On inner quermasses of convex bodies.
\newblock {\em Arch. Math. (Basel)}, 52(4):402--406, 1989.

\bibitem{Mic80}
C.~A. Micchelli.
\newblock A constructive approach to {K}ergin interpolation in {$\mathbf{R}^k$}: multivariate {B}-splines and {L}agrange interpolation.
\newblock {\em Rocky Mountain J. Math.}, 10(3):485--497, 1980.

\bibitem{MyrTanTatTko25}
S.~Myroshnychenko, C.~Tang, K.~Tatarko, and T.~Tkocz.
\newblock Stability of simplex slicing.
\newblock {\em Discrete Comput. Geom.}, 76(1):491--507, 2026.

\bibitem{NayTko23}
P.~Nayar and T.~Tkocz.
\newblock Extremal sections and projections of certain convex bodies: a survey.
\newblock In {\em Harmonic analysis and convexity}, volume~9 of {\em Adv. Anal. Geom.}, pages 343--390. De Gruyter, Berlin, 2023.

\bibitem{OlsVer96}
G.~Olshanski and A.~Vershik.
\newblock Ergodic unitarily invariant measures on the space of infinite Hermitian matrices.
\newblock In {\em Contemporary mathematical physics}, volume 175 of {\em Amer. Math. Soc. Transl. Ser. 2}, pages 137--175. Amer. Math. Soc., Providence, RI, 1996.

\bibitem{Phi72}
J.~Philip.
\newblock Plane sections of simplices.
\newblock {\em Math. Programming}, 3:312--325, 1972.

\bibitem{Pow81}
M.~J.~D. Powell.
\newblock {\em Approximation theory and methods}.
\newblock Cambridge University Press, 1981.

\bibitem{Roo87}
C.~Roos.
\newblock On the volume of an $n$-dimensional simplex.
\newblock {\em Nieuw Arch. Wisk. (4)}, 5(3):359--365, 1987.

\bibitem{Sle69}
D.~Slepian.
\newblock The content of some extreme simplexes.
\newblock {\em Pacific J. Math.}, 31:795--808, 1969.

\bibitem{Som29}
D.~M.~Y. Sommerville.
\newblock {\em An introduction to the geometry of $N$ dimensions}.
\newblock Methuen \& Co., London, 1929.

\bibitem{Tal03}
I.~Talata.
\newblock A volume formula for medial sections of simplices.
\newblock {\em Discrete Comput. Geom.}, 30(2):343--353, 2003.

\bibitem{Tan24}
C.~Tang.
\newblock Simplex slicing: an asymptotically-sharp lower bound.
\newblock {\em Adv. Math.}, 451:109784, 2024.

\bibitem{Var73}
G.~Varsi.
\newblock The multidimensional content of the frustum of the simplex.
\newblock {\em Pacific J. Math.}, 46:303--314, 1973.

\bibitem{Wal68}
D.~W. Walkup.
\newblock A simplex with a large cross section.
\newblock {\em Amer. Math. Monthly}, 75:34--36, 1968.

\bibitem{Web96}
S.~Webb.
\newblock Central slices of the regular simplex.
\newblock {\em Geom. Dedicata}, 61(1):19--28, 1996.

\bibitem{Wei71}
H.~Weisberg.
\newblock The distribution of linear combinations of order statistics from the uniform distribution.
\newblock {\em Ann. Math. Statist.}, 42:704--709, 1971.

\bibitem{WeiMar84}
B.~Weissbach and H.~Martini.
\newblock Zur besten {B}eleuchtung konvexer {P}olyeder.
\newblock {\em Beitr. Algebra Geom.}, 17:151--168, 1984.

\bibitem{Yet99}
D.~N. Yetter.
\newblock The area of the medial parallelogram of a tetrahedron.
\newblock {\em Amer. Math. Monthly}, 106(10):956--958, 1999.

\bibitem{Yet10}
D.~N. Yetter.
\newblock On a formula relating volumes of medial sections of simplices.
\newblock {\em Discrete Comput. Geom.}, 43(2):339--345, 2010.

\end{thebibliography}
\end{document}